\documentclass[12pt]{amsart}
\usepackage{etex}
\usepackage{graphicx}
\usepackage{epstopdf}
\usepackage{subcaption}

\usepackage{cite}
\usepackage{tikz, tikz-cd, tkz-graph}

\usetikzlibrary{arrows, patterns}
\usetikzlibrary{arrows.meta,calc,shapes.geometric}
\usetikzlibrary{decorations.pathreplacing}

\usepackage[margin=1in]{geometry}
\usepackage{times}
\usetikzlibrary{decorations.pathreplacing}
\usepackage{xcolor}

\usepackage{hyperref}
\hypersetup{
  colorlinks,
  linkcolor={red!50!black},
  citecolor={blue!50!black},
  urlcolor={blue!80!black}
}

\usepackage[english]{babel}
\usepackage{amsmath,amssymb,amsthm}
\usepackage{xypic}
\usepackage{longtable}
\usepackage{array}

 \usepackage[enableskew]{youngtab}

\usepackage{epsfig}
\usepackage{hyperref}
\usepackage{enumitem}

\newlist{notation}{description}{1}
\setlist[notation]{
  style=unboxed,
  font=\normalfont,
  labelindent=2em,
  leftmargin=!,
  labelwidth=4em,
  labelsep=1em,
  itemsep=.8\baselineskip
}

\usepackage{booktabs}
 \usepackage{longtable} 
 \usepackage{pdflscape} 
 \usepackage{colortbl} 
 \usepackage{arydshln} 
 \usepackage{calc} 
\usepackage[vcentermath]{genyoungtabtikz}
\Yboxdim{6pt}
\usepackage{tikz}
\usetikzlibrary{arrows.meta,decorations.pathreplacing}

\graphicspath{{./images/}}

\newtheorem{thm}{\bf Theorem}[section]
\newtheorem{eg}[thm]{\bf Example}
\newtheorem{prop}[thm]{\bf Proposition}
\newtheorem{cor}[thm]{\bf Corollary}
\newtheorem{mydef}[thm]{\bf Definition}
\newtheorem{lem}[thm]{\bf Lemma}

\theoremstyle{remark}
\newtheorem{rem}[thm]{\bf Remark}

\newcommand{\CC}{\mathbb{C}}

\newcommand{\ZZ}{\mathbb{Z}}

\newcommand{\QH}{\mathrm{QH}}

\DeclareMathOperator{\diag}{diag}

\DeclareMathOperator{\Spec}{\mathrm{Spec}}

\DeclareMathOperator{\GL}{\mathrm{GL}}

\DeclareMathOperator{\Gr}{\mathrm{Gr}}
\DeclareMathOperator{\Sym}{\mathrm{Sym}}

\DeclareMathOperator{\Mat}{\mathrm{Mat}}

\DeclareMathOperator{\Sh}{\mathrm{Sh}}
\DeclareMathOperator{\Jac}{\mathrm{Jac}}

\renewcommand{\emptyset}{\varnothing}

\newcolumntype{C}[1]{>{\centering\let\newline\\\arraybackslash\hspace{0pt}}m{#1}}

\newcommand{\RectCoord}[2]{%
\tikz[baseline=-0.6ex]{
  \node[
    draw,
    minimum width=16.5mm,
    minimum height=7mm,
    inner sep=1pt
  ] {\tiny $#1\times #2$};
}%
}

\newcommand{\AugCoord}[3]{%
\tikz[baseline=-2.0ex]{
  \draw (0,0) rectangle (0.34,-1.38);

  \draw[->] (0.17,-0.40) -- (0.17,-0.08);
  \draw[->] (0.17,-0.98) -- (0.17,-1.30);
  \node[fill=white,inner sep=0.5pt] at (0.17,-0.69) {\tiny $#1$};

  \draw (0.34,0) rectangle (1.73,-0.78);
  \node at (1.035,-0.39) {\tiny $#2\times #3$};
}%
}

\title[]{Hidden critical points of the Eguchi--Hori--Xiong mirror}

\author[L.~Chen]{L.~Chen}
\address{Linda Chen \newline \indent Department of Mathematics and Statistics, Swarthmore College, Swarthmore, PA 19081}
\email{lchen@swarthmore.edu}

\author[E.~Kalashnikov]{E.~Kalashnikov}
\address{Elana Kalashnikov \newline \indent  Department of Pure Mathematics, University of Waterloo,
Waterloo, Canada N2L 3G1}
\email{e2kalash@uwaterloo.ca}

\thanks{LC is supported by a Simons Fellowship in Mathematics. EK is supported by an NSERC Discovery Grant.}

\begin{document}
\begin{abstract} The Eguchi--Hori--Xiong superpotential $f$ for the Grassmannian often has missing critical points: there are too few to determine the quantum cohomology ring. We show that the missing critical points can be recovered by taking a scheme-theoretic closure of the relative critical locus of an extension of $f$ by additional parameters, then specializing them. We then show that mutation of Pl\"ucker coordinates can be used as an alternative to closure.  Our results are independent of the Marsh--Rietsch or the Lie-theoretic mirror.
\end{abstract}

\maketitle

\section{Introduction} 
Mirror symmetry predicts that the quantum cohomology ring of a Fano manifold $X$ can be determined by the critical locus of a mirror superpotential $W$:
\[\QH^*(X) \cong \Jac(W),\]
where $\Jac(W)$ is the Jacobi ring. 
This is part of the mirror theorems for Fano toric varieties \cite{givental,lian,horivafa}.   

Let $\Gr(n,r)$ be the Grassmannian of $r$-dimensional quotients of $\CC^n.$ There have been many mirror proposals for $\Gr(n,r)$ \cite{eguchi,gusharpe,rietsch2006,totalpositivity,MarshRietsch,flagdegenerations}. The oldest of these proposals, the Eguchi--Hori--Xiong (EHX) mirror, is a beautiful Laurent polynomial $f: T \to \CC$, where $T$ is a torus of the same dimension as $\Gr(n,r)$. However, it often has too few critical points to encode the entire quantum cohomology ring.

The Pl\"ucker coordinate mirror, introduced by Marsh--Rietsch \cite{MarshRietsch}, views the EHX mirror 
\[f_{rec}: T_{rec} \times \CC \to \CC\]
 as a function on a particular cluster torus $T_{rec}$ in the Grassmannian (where the second factor is the quantum parameter), and then extends it via mutation to a function on an open set in the Grassmannian, $\Gr(n,r)^\circ$. The global Pl\"ucker coordinate mirror 
recovers the missing critical points and hence the entire quantum cohomology ring. This result relies on the Lie-theoretic mirror, which is another deep piece of technology. 

In this paper, we recover these hidden critical points, using only elementary methods: Schur identities and three-term Pl\"ucker relations. We define an extension of $f_{rec}$ to a map 
\[W_{rec}: T_{rec} \times \CC^r \to \CC,\] with $r-1$ additional parameters; $f_{rec}$ is the restriction of $W_{rec}$ to a special locus.  Taking the closure of the relative critical locus of $W_{rec}$ \emph{then} restricting to the special locus allows us to see the missing critical points in the limit, and obtain a natural isomorphism with $\Spec(\QH^*(\Gr(n,r)))$. We thus recover the entire quantum cohomology ring from a Laurent polynomial mirror. 

We also show a cluster algebra analogue; we extend $W_{rec}$ to $\Gr(n,r)^\circ \times \CC^r$. Global derivatives on $\Gr(n,r)$ are difficult to work with, but the cluster local derivatives are not globally regular. We thus consider the ideal $J$ of \emph{regular} linear combinations of these local derivatives, and show that the closure of the relative critical locus of $W_{rec}$ in $\Gr(n,r)^\circ \times \CC^r$ is $Z(J)$. 
These results are independent of what has been proved about either the Lie-theoretic mirror or the Pl\"ucker coordinate mirror. 

We now describe the results in more detail. Pl\"ucker coordinates generate the homogeneous coordinate ring of $\Gr(n,r)$; they can be indexed by the set of partitions fitting into an $r \times (n-r)$ box.  

Let ${\mathcal{M}}$ be the set of rectangular partitions that are maximally wide or tall (and, by convention, the empty set). We always consider functions on  
\[\Gr(n,r)^\circ=\cap_{\lambda \in \mathcal{M}} \{p_{\lambda} \neq 0\},\]
and we normalize by setting $p_\emptyset=1.$  The coordinate ring of $\Gr(n,r)^\circ$ has a cluster structure \cite{scott,MarshRietsch}; one distinguished cluster is the \emph{rectangles cluster}, consisting of Pl\"ucker coordinates indexed by all rectangular partitions fitting inside an $r \times (n-r)$ box:
\[\mathcal{C}_{rec}:=\{p_\lambda: \lambda= i \times j \subseteq r \times (n-r), i \times j \neq \emptyset\}.\]
The frozen variables are $p_{\lambda}, \lambda \in \mathcal{M}$. 

Denote by $f_{rec}$ the original EHX proposal, and $W_{rec}$ the variation introduced here. Both mirrors are head-over-tail sums over the arrows in specific quivers, which are dual to an $r \times (n-r)$ grid. The contribution from each arrow is the ratio of  labels assigned to the head of the arrow over the tail of the arrow. We take the labeling suggested by \cite{MarshRietsch}, and illustrate the two quivers in the case of $\Gr(5,3)$, the original EHX proposal  $f_{rec}$ on the left, and $W_{rec}$ on the right:

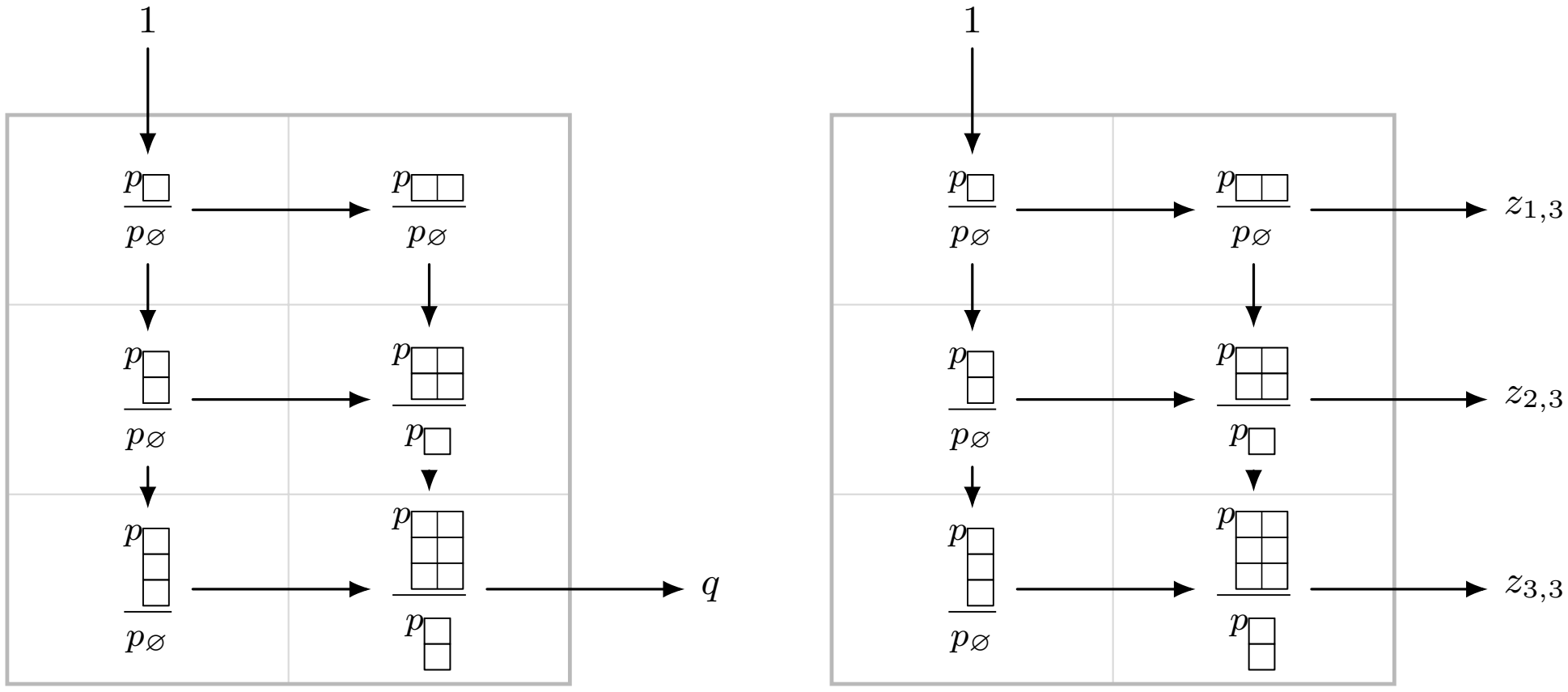
\[
\begin{array}{c@{\qquad}c}

\begin{tikzpicture}[
  x=2.3cm,
  y=1.55cm,
  functionvertex/.style={
    inner sep=1.5pt,
    fill=white,
    font=\tiny
  },
  externalvertex/.style={
    inner sep=1.5pt,
    fill=white,
    font=\scriptsize
  },
  arrow/.style={
    -{Latex[length=1.8mm,width=1.4mm]},
    line width=0.6pt,
    line cap=round,
    line join=round,
    shorten <=2pt,
    shorten >=2pt
  }
]


\draw[thin,gray!30]
  (0,0) grid[xstep=1,ystep=1] (2,3);

\draw[line width=0.9pt,gray!55]
  (0,0) rectangle (2,3);

\node[functionvertex] (v11) at (0.5,2.5)
  {$\displaystyle \frac{p_{\yng(1)}}{p_{\emptyset}}$};

\node[functionvertex] (v12) at (1.5,2.5)
  {$\displaystyle \frac{p_{\yng(2)}}{p_{\emptyset}}$};

\node[functionvertex] (v21) at (0.5,1.5)
  {$\displaystyle \frac{p_{\yng(1,1)}}{p_{\emptyset}}$};

\node[functionvertex] (v22) at (1.5,1.5)
  {$\displaystyle \frac{p_{\yng(2,2)}}{p_{\yng(1)}}$};

\node[functionvertex] (v31) at (0.5,0.5)
  {$\displaystyle \frac{p_{\yng(1,1,1)}}{p_{\emptyset}}$};

\node[functionvertex] (v32) at (1.5,0.5)
  {$\displaystyle \frac{p_{\yng(2,2,2)}}{p_{\yng(1,1)}}$};

\node[externalvertex] (vin) at (0.5,3.5) {$1$};
\node[externalvertex] (q) at (2.5,0.5) {$q$};

\draw[arrow] (v11) -- (v12);
\draw[arrow] (v21) -- (v22);
\draw[arrow] (v31) -- (v32);

\draw[arrow] (v32) -- (q);

\draw[arrow] (vin) -- (v11);

\draw[arrow] (v11) -- (v21);
\draw[arrow] (v21) -- (v31);

\draw[arrow] (v12) -- (v22);
\draw[arrow] (v22) -- (v32);

\end{tikzpicture}

&

\begin{tikzpicture}[
  x=2.3cm,
  y=1.55cm,
  functionvertex/.style={
    inner sep=1.5pt,
    fill=white,
    font=\tiny
  },
  externalvertex/.style={
    inner sep=1.5pt,
    fill=white,
    font=\scriptsize
  },
  arrow/.style={
    -{Latex[length=1.8mm,width=1.4mm]},
    line width=0.6pt,
    line cap=round,
    line join=round,
    shorten <=2pt,
    shorten >=2pt
  }
]


\draw[thin,gray!30]
  (0,0) grid[xstep=1,ystep=1] (2,3);

\draw[line width=0.9pt,gray!55]
  (0,0) rectangle (2,3);

\node[functionvertex] (w11) at (0.5,2.5)
  {$\displaystyle \frac{p_{\yng(1)}}{p_{\emptyset}}$};

\node[functionvertex] (w12) at (1.5,2.5)
  {$\displaystyle \frac{p_{\yng(2)}}{p_{\emptyset}}$};

\node[functionvertex] (w21) at (0.5,1.5)
  {$\displaystyle \frac{p_{\yng(1,1)}}{p_{\emptyset}}$};

\node[functionvertex] (w22) at (1.5,1.5)
  {$\displaystyle \frac{p_{\yng(2,2)}}{p_{\yng(1)}}$};

\node[functionvertex] (w31) at (0.5,0.5)
  {$\displaystyle \frac{p_{\yng(1,1,1)}}{p_{\emptyset}}$};

\node[functionvertex] (w32) at (1.5,0.5)
  {$\displaystyle \frac{p_{\yng(2,2,2)}}{p_{\yng(1,1)}}$};

\node[externalvertex] (win) at (0.5,3.5) {$1$};

\node[externalvertex] (z13) at (2.5,2.5) {$z_{1,3}$};
\node[externalvertex] (z23) at (2.5,1.5) {$z_{2,3}$};
\node[externalvertex] (z33) at (2.5,0.5) {$z_{3,3}$};

\draw[arrow] (w11) -- (w12);
\draw[arrow] (w21) -- (w22);
\draw[arrow] (w31) -- (w32);

\draw[arrow] (w12) -- (z13);
\draw[arrow] (w22) -- (z23);
\draw[arrow] (w32) -- (z33);

\draw[arrow] (win) -- (w11);

\draw[arrow] (w11) -- (w21);
\draw[arrow] (w21) -- (w31);

\draw[arrow] (w12) -- (w22);
\draw[arrow] (w22) -- (w32);

\end{tikzpicture}

\end{array}
\]
As suggested by the labels, we view these two mirrors as functions on the rectangles cluster torus in the Grassmannian $T_{rec}$, or in the case of the new mirror, on $T_{rec} \times \CC^r.$ The quivers are called ladder diagrams. 

We label the parameters by $z_{i,n-r+1}$, $i=1,\dots,r$; these are the key ingredient to our construction. When the choice of these parameters is generic, $W_{rec}$ may have more critical points than $f_{rec}$: as $z_{1,n-r+1},\dots, z_{r-1,n-r+1}$ approach $0$, some of these extra critical points appear in the limit as those missing from the EHX mirror. This is illustrated in Example \ref{eg:Gr42}.

The EHX mirror $f_{rec}$ can be obtained from $W_{rec}$, by applying the \emph{truncation map} 
\[
T:\CC[z_{1,n-r+1},\dots,z_{r,n-r+1},q]
\longrightarrow \CC[q],
\qquad T(q)=q,
T(z_{i,n-r+1})=
\begin{cases}
0, & 1\le i<r,\\
q, & i=r.
\end{cases}.
\]
This corresponds to restriction of $W_{rec}$ to the domain of $f_{rec}$; i.e. they agree on their common domain. 

We extend $T$ to various coordinate rings, letting it act non-trivially only on the $z_{i,n-r+1}$ -- note that it is surjective and hence maps ideals to ideals.
Let $I_{rec}$ be the relative Jacobi ideal of $W_{rec}$; i.e. the ideal generated by  the partial derivatives $\frac{\partial W_{rec}}{\partial p_{i \times j}}$ corresponding to rectangular Pl\"ucker coordinates. 
\begin{thm}  Then
\[\QH^*(\Gr(n,r))_{(q)} \cong \CC[\Gr(n,r)^\circ][q]/T(I_{rec} \cap \CC[\Gr(n,r)^\circ \times \CC^r]).\]
\end{thm} 
We can re-state this geometrically by looking at the relative critical locus of $W_{rec}$ prior to truncation.  We call the locus in $\Gr(n,r)^\circ$ where Pl\"ucker coordinates satisfy all Schur polynomial identities the Vandermonde locus $V \subset \Gr(n,r)^\circ$.
\begin{thm} The scheme-theoretic closure of the relative critical locus of $W_{rec}$ is the image of a particular section of 
\[\Gr(n,r)^\circ \times \CC^r \to \Gr(n,r)^\circ\]
restricted to the Vandermonde locus.
\end{thm} 
Thus to obtain quantum cohomology, we take the intersection of the image of this section with the constant section given by $x \mapsto (x,(0,\dots,0,q))$. 

The last result of the paper is another description of the quantum cohomology ideal using mutation rather than closure. Marsh--Rietsch showed that the EHX mirror has a global expression on $\Gr(n,r)^\circ$;
the same is true for $W_{rec}$. 
For each $\lambda \in \mathcal{M}$ that is not the maximally wide and tall rectangle $r \times (n-r)$, define $\lambda'$ to be the unique partition fitting into an $r \times (n-r)$ box and obtained from $\lambda$ by adding an extra box. Then
\begin{equation} 
\label{eq:defn}W:=\sum_{\lambda \in  \mathcal{M}-\{r \times (n-r)\}} \frac{p_{\lambda'}}{p_\lambda}+\sum_{i=1}^r \frac{p_{(i-1) \times (n-r-1)} z_{i,n-r+1}}{p_{i \times (n-r)}}.\end{equation}
We can expand $W$ in any cluster, producing Laurent polynomials $W_{\mathcal{C}}$ in the cluster variables from $\mathcal{C}$. When expanded in the {rectangles cluster}, we obtain $W_{rec}$ as defined above.

 Set $D_{\mathcal{C},x}:=x \frac{\partial}{\partial x} W_{\mathcal{C}}$ for a cluster $\mathcal{C}$ from a plabic graph, and $x \in \mathcal{C}$. Define the $\CC[\Gr(n,r)^\circ][\mathbf z]$-ideal 
\[J:=\Bigl\{\sum a_{\mathcal{C},x} D_{\mathcal{C},x}: a_{\mathcal{C},x} \in \CC[\Gr(n,r)^\circ][\mathbf z] \Bigr\} \cap \CC[\Gr(n,r)^\circ][\mathbf z].\]

\begin{thm} \label{thm:intro3} Let $ \QH^*(\Gr(n,r))_{(q)}$ be the localization of quantum cohomology at the formal variable $q$. There is an isomorphism
\[\CC[\Gr(n,r)^\circ][q]/T(J) \cong \QH^*(\Gr(n,r))_{(q)}.\]
Moreover, it suffices to only consider a small and explicit set of mutations related to cyclic shifts in the above construction. 
\end{thm}
\paragraph{\emph{Plan of the paper}} In \S \ref{sec:background}, we review some useful material about quantum cohomology and the coordinate ring of the Grassmannian. In \S \ref{sec:closure}, we show that quantum cohomology can be recovered by taking the scheme-theoretic closure. In \S \ref{sec:mutation}, we prove a similar result using the cluster structure, but delay the proof of the main combinatorial ingredient, Theorem \ref{thm:combo}. This theorem is then proved in \S \ref{sec:proof}.

\section*{Acknowledgements}
The authors thank Konstanze Rietsch for helpful comments.

\section*{AI declaration}
AI (ChatGPT 6.1) was used for computations and analysis of examples to gain insight, to generate TikZ code, and in literature searches. It was also used to check drafts for notational and mathematical inconsistencies. It suggested the interpretation of $1-C_{s,t}$ as a path sum (used in the proof of Theorem \ref{thm:othersum}), and was helpful in sorting through the plethora of Pl\"ucker identities in \S \ref{sec:proof}.





\section{Background material} \label{sec:background}
Here we recall some well-known but useful facts about the quantum cohomology and cluster structure of $\Gr(n,r)$. 
\subsection{Quantum cohomology of $\Gr(n,r)$}
We first set some conventions for symmetric function notation. We denote the ring of symmetric polynomials in $r$ variables $\Lambda:=\CC[x_1,\dots,x_r]^{\Sym(r)}.$ We let $\Lambda^\circ$ denote the localization of $\Lambda$ obtained by inverting the Schur polynomials indexed by $\mathcal M$. We use $i \times j$ to refer to the length $i$ partition $(j,\dots,j)$, and take the convention that $i \times 0=0 \times j=\emptyset$.  An appearance of $s^t$ in a sequence giving a partition indicates $t$ rows of length $s$. For a partition $\lambda$, we say $(i,j) \in \lambda$ if $\lambda_i \geq j.$

Quantum cohomology keeps track of enumerative information coming from curve counts, via Gromov--Witten invariants; it has additional parameters, the quantum parameters; when these are set to $0$, one recovers classical cohomology.

 The quantum cohomology ring of $\Gr(n,r)$ can be described as a quotient of $\Lambda[q]$ modulo the ideal $I_q$ of \emph{quantum relations}. Here $q$ is the quantum parameter. Schubert classes are represented by the images of Schur polynomials $s_{\lambda}, \lambda \subseteq r \times (n-r)$.

We recall the rim-hook removal rule of Bertram--Ciocan--Fontanine--Fulton \cite{bertram}. If $\lambda$ is a partition with $\lambda_1> n-r,$ let $\tilde{\lambda}$ be the shape formed by removing a length $n$-hook from $\lambda$, starting at the top right corner. If $\tilde{\lambda}$ is not a partition, or no such hook exists, 
\[s_\lambda \in I_q.\]
Otherwise, let $h$ be the height of the hook. Then
\[s_\lambda-(-1)^{h+r}q s_{\tilde{\lambda}} \in I_q.\]

We consider powers of $s_{r \times 1}$. For $ 1\leq k \leq n-r$, 
\[s_{r \times 1}^k=s_{r \times k}.\]
Using a rim-hook removal,
\[s_{r \times 1}^{n-r+1} - q s_{(r-1) \times (n-r)} \in I_q.\]
It follows by induction that for $1 \leq i \leq r,$
\[s_{r \times 1}^{n-r+i}-q^i s_{(r-i) \times (n-r)} \in I_q.\]
In particular, 
\[s_{r \times 1}^{n}-q^r \in I_q.\]

Modulo $I_q$, $s_{r \times 1}, s_{r \times 1}^2, \dots, s_{r \times 1}^n$ are all $q$-power multiples of some $s_{\lambda}, \lambda \in \mathcal{M}$ and every such partition appears. Localizing $q$ thus also localizes all frozen classes. 

We can thus define $\pi$ as the natural map
\[\pi: \Lambda^\circ[q] \to \QH^*(\Gr(n,r))_{(q)}.\]
From now on, we always work with $q$-localized quantum cohomology, and by an abuse of notation, we also denote by $I_q$ its localization in $\Lambda^\circ[q]$, so that $\ker(\pi)=I_q$. 

The ideal of quantum relations $I_q$ is well-known to be generated by
\[(h_{n-r+1},\dots,h_{n-1}, h_n+(-1)^r q),\]
where $h_i$ is the complete homogeneous symmetric polynomial. 

For this paper, it will be convenient to work with a different generating set of $I_q \subset \Lambda^\circ[q]$.
\begin{prop}\label{prop:altgens}
The ideal of quantum relations, $I_q \subset \Lambda^\circ[q]$ is equal to 
\[\left(\frac{s_{i \times (n-r+1)}}{s_{(i-1) \times (n-r)} }-\delta_{i,r}q: i \in \{1,\dots,r\}\right).\]
Here $\delta_{i,r}$ is the Kronecker delta function. 
\end{prop}
\begin{proof}
We temporarily name the ideal in the claim $I_q'$. 
That $I_q' \subset I_q$ follows immediately from the rim-hook removal rule. To see equality, we show that for $i=1,\dots,r,$
\begin{equation} \label{eq:hypothesis} h_{n-r+i} -(-1)^{i-1} \frac{s_{i \times (n-r+1)}}{s_{(i-1) \times (n-r)} }\in I_q'.\end{equation}
We prove this by induction on $i$.  Note that 
\[s_{1 \times (n-r+1)}=h_{n-r+1},\]
so the base case holds. 

Now assume that \eqref{eq:hypothesis} holds for $j=1,\dots,i-1.$  By Jacobi--Trudi 
\[s_{i\times(n-r+1)}=
\det
\begin{pmatrix} h_{n-r+1-s+t} \end{pmatrix}_{\substack{1 \leq s,t \leq i}}.
\]
By the induction hypothesis, modulo $I_q'$, the last column has only one non-zero entry, which is $h_{n-r+i}$ in the first row. So 
\[s_{i\times(n-r+1)}\equiv (-1)^{i-1} h_{n-r+i} s_{(i-1) \times (n-r)} \pmod{I_q'}.\]
Therefore (recalling that $I_q'$ is an ideal in $\Lambda^\circ[q]$),
\[\frac{s_{i \times (n-r+1)}}{s_{(i-1) \times (n-r)} }-\delta_{i,r}q \equiv (-1)^{i-1} h_{n-r+i}-\delta_{i,r}q \pmod{I_q'}.\]
So \eqref{eq:hypothesis} holds for $i.$
\end{proof}
 We therefore view the map $\pi: \Lambda^\circ[q] \to \QH^*(\Gr(n,r))_{(q)}$ as the projection $\pi: \Lambda^\circ[q] \to \Lambda^\circ[q]/I_q$. 
 \subsection{Pl\"ucker coordinates on $\Gr(n,r)$}
 If we construct $\Gr(n,r)$ as a GIT quotient $\Mat(r \times n)/\!/\GL(r)$, the Pl\"ucker coordinates are generators of the homogeneous coordinate ring given by taking minors of the $r \times n$ matrices. They are thus indexed by size $r$ subsets of $\{1,\dots,n\}$. This is in bijection with the set of partitions $\lambda$ that fit into an $r \times (n-r)$ box. 
 
 We fix a bijection between these sets, as we will need both indexing conventions. Starting with a partition $\lambda \subseteq r \times (n-r)$, we draw $\lambda$ in an $r \times (n-r)$ grid, and consider the $n$ right/up steps required to traverse the grid from the bottom left corner to the top right corner, following the path given by the boundary of $\lambda$. Then the subset $J_\lambda$ is just the set of vertical steps. 

We will need the notion of hook partitions. 
\begin{mydef} A partition of the form $(k,1^{j-1})$  is called a \emph{hook}. We denote this partition $H_{j,k}$, so that it has width $k$ and length $j$.
\end{mydef}
Note that the size $r$ subset corresponding to $H_{j,k}$ is the set $(\{1,\dots,r\}-\{r-j+1\}) \cup \{r+k\}$, i.e. the set obtained by replacing $r-j+1$ with $r+k$ in $\{1,\dots,r\}.$

The following result is used in the literature but we include a short proof for self-containment. 
\begin{lem} \label{prop:hookgens} On the locus where $p_{\emptyset} \neq 0$, every Pl\"ucker coordinate can be written as a polynomial in the hook Pl\"ucker coordinates $p_{H_{i,j}}$ with coefficients in $\ZZ[p_{\emptyset}^\pm].$
\end{lem}
\begin{proof} Let $A \in \Mat(r \times n)$ be a full rank matrix, and assume that $p_{\emptyset}\neq 0$. Consider the $r \times (n-r)$ matrix 
\[B=[(-1)^{r-j}p_{H_{r-j+1,k}}/p_{\emptyset}]_{\substack{1 \leq j \leq r, \\ 1 \leq k \leq n-r}}\]
 and set $A'=[I_r B]$. Then the proof of Lemma 1 in \cite[\S9.1]{Fulton1997} shows that $p_J(A)/p_\emptyset(A)=p_J(A')$ for any Pl\"ucker index $J$. In particular, $p_J$ is a polynomial in the hook Pl\"ucker coordinates with coefficients in $\ZZ[p_{\emptyset}^\pm].$
\end{proof}

We define the Schur evaluation map $\Psi$
\[
\Psi:\CC[\Gr(n,r)^\circ] \longrightarrow\Lambda^\circ,
\qquad
\Psi(p_\lambda)=s_\lambda.
\]
This is restriction to the Vandermonde locus. 
\begin{lem} \label{lem:psiextension} The Schur evaluation map $\Psi$ extends to a morphism 
\[\CC[\Gr(n,r)^\circ]_{x \in \mathcal{C}} \to (\Lambda^\circ)_{\Psi(x): x \in \mathcal{C}}\]
 for any cluster $\mathcal{C}$ arising from a {plabic graph}. 
\end{lem}
\begin{proof} Since $\Psi(p_\lambda)=s_\lambda \neq 0$ for any Pl\"ucker coordinate $p_{\lambda}$, it is clear that $\Psi$ extends to the localization at Pl\"ucker coordinates. As all cluster variables coming from plabic graphs are Pl\"ucker coordinates, this proves the claim. 
\end{proof}
We often view $\Psi$ as a map between these rings with additional $z_{i,n-r+1}$ variables, where $\Psi$ acts only on the coefficients.

\subsection{Cluster structure of $\Gr(n,r)$}
The part of the cluster structure we are interested in comes from the three-term Pl\"ucker relations of $\Gr(n,r)$; these connect the clusters coming from reduced plabic graphs; in these cases, all cluster variables are Pl\"ucker coordinates; see for example \cite{RW}. In this paper, all clusters are assumed to come from plabic graphs. 

 Below, we will need none of the combinatorics of plabic graphs, just the fact that they are all mutation-connected to the rectangles cluster, and that their mutations come from three-term Pl\"ucker relations, which we now recall. 

Fix $1  \leq i<j<k<\ell \leq n$, and let $S$ be a size $r-2$  subset of $\{1,\dots,n\}-\{i,j,k,\ell\}$. Let $Spq$ denote the union of $S$ with $\{p,q\}$. Then the three-term Pl\"ucker relation is:
\[p_{Sik}p_{Sj\ell}=p_{Sij}p_{Sk\ell}+p_{Si\ell}p_{Sjk}.\]
Given a Pl\"ucker relation for $\Gr(n,r)$, we can obtain a Pl\"ucker relation for $\Gr(n,n-r)$, by replacing each indexing set $J$ with $\{n-a+1: a \not \in J\}.$ 
If we index the Pl\"ucker coordinates by partitions, this corresponds to transposing each partition that appears in the original Pl\"ucker relation. 

Given a three-term Pl\"ucker relation, we can apply a permutation of $\{1,\dots,n\}$ and obtain a new Pl\"ucker relation, provided the permutation preserves the order of $i<j<k<\ell.$

We introduce now a special type of exchange relation that we will use repeatedly in the paper. 
 Fix $1 \leq i \leq r$, and let $1 \leq j <i$, $1 \leq k < n-r$.  We define the exchange relation $E^i_{j,k}$ to be:
\begin{equation}\label{eq:exchange}
p_{\RectCoord{j}{k}}\,
p_{\AugCoord{i}{j}{k}}
=
p_{\RectCoord{(j\mkern-2mu-\mkern-2mu1)}{k}}\,
p_{\AugCoord{i}{(j\mkern-2mu+\mkern-2mu1)}{k}}
+
p_{\RectCoord{j}{(k\mkern-2mu+\mkern-2mu1)}}\,
p_{\AugCoord{i}{j}{(k\mkern-2mu-\mkern-2mu1)}}.
\end{equation}
\begin{lem} For $1 \leq i \leq r$ and $1 \leq j <i$, $1 \leq k < n-r$, the exchange relation $E^i_{j,k}$ is a valid three-term Pl\"ucker relation in $\Gr(n,r)$.
\end{lem}
\begin{proof} To see that this is a three-term Pl\"ucker relation, we re-write the indices of the Pl\"ucker coordinates as subsets of $\{1,\dots,n\}$.
Let 
\[S=\{1,\dots, r-i,r-i+2,\dots, r-j,r-j+k+2,\dots,r+k\}\]
 and set $p=r-i+1,q=r-j+1,s=r-j+k+1,t=r+k+1$. Then $p<q<s<t$, and  
\[p_{\RectCoord{j}{k}}=p_{\{1,\dots,r-j,r-j+k+1,\dots,r+k\}}=p_{Sps},\]
\[p_{\AugCoord{i}{j}{k}}=p_{\{1,\dots,r-i, r-i+2, \dots, r-j+1,r-j+k+2,\dots,r+k+1\}}=p_{Sqt}.\]
Thus there is a three-term Pl\"ucker relation:
\[p_{Sps}p_{Sqt}=p_{Spq} p_{Sst}+p_{Spt}p_{Sqs}.\]
It is now easy to see that the right-hand side matches up with the claimed exchange relation. 
\end{proof}
We will sometimes also use the transpose of this relation. 

If we do not append the additional column of length $i$ in the above Pl\"ucker relation, it no longer holds. However, the resulting equation is a well-known Schur polynomial identity, which we will also need. It can be proved by Desnanot--Jacobi. 
\begin{lem} \label{lem:identity} The following Schur polynomial identity holds:
\[s_{j\times k}^2
=
s_{j\times(k-1)}s_{j\times(k+1)}
+
s_{(j-1)\times k}s_{(j+1)\times k}.\]
\end{lem}

\section{Finding hidden critical points by closure} \label{sec:closure}
We define the infinite ladder quiver to be $\mathcal{L}^\infty$, which has vertices
\[\mathcal{L}^\infty_0:=\{(0,1),(i,j): 1 \leq i \leq r, 1 \leq j < \infty\}.\]
The arrow set $\mathcal{L}^\infty_1$ is given by all arrows $(i,j) \to (i,j+1)$ and $(i,j) \to (i+1,j)$, whenever all vertices are in the ladder quiver. For an arrow or path, we write $s(\cdot)$ and $t(\cdot)$ for its source and target, respectively. 

We define a truncated ladder quiver $\mathcal{L}$, defined by taking the $r \times (n-r)$ grid of vertices $(i,j): 1 \leq i \leq r, 1 \leq j \leq n-r$ -- the \emph{internal} vertices --  and considering only arrows with either source or target one of these vertices. Since some of the arrows have source or target outside of the grid, $\mathcal{L}$ contains some additional vertices, which we call the \emph{external vertices}:
\[\{(0,1)\} \cup \{(i,n-r+1): 1 \leq i \leq r\}.\]

We assign labels to the vertices of the truncated ladder quiver as follows. We label the vertex $(0,1)$ to be $z_{0,1}=1$. For internal vertices, we assign the label
\[z_{i,j}:=\frac{p_{i \times j}}{p_{(i-1) \times (j-1)}}.\]
The remaining external vertices in $\mathcal{L}$ are labeled by the $z_{i,n-r+1}$. For an example, see the diagram in the introduction in the case of $\Gr(5,3)$.

\begin{prop}\label{prop:ladder} The expansion of $W$ in the cluster chart $\mathcal{C}_{rec}$ is 
 \[W_{rec}=\sum_{a \in \mathcal{L}_1} \frac{z_{t(a)}}{z_{s(a)}}.\]
\end{prop}
\begin{proof} 
We start with $W_{rec}$, and sum over rows of vertical arrows in the ladder quiver, and columns of horizontal arrows. 

 For each $1 \leq j < n-r$, the sum of all contributions of arrows $(i,j) \to (i,j+1)$, $1 \leq i \leq r$ simplifies by  using for each $i$ the  transpose of the Pl\"ucker relation $E^{j+1}_{j,i}$: 
\[p_{i \times j}\,p_{(j+1,j^i)}
=p_{i \times (j-1)}\,p_{(i+1)\times(j+1)}+p_{(i+1)\times j}\,p_{(j+1,j^{i-1})}.\]
The sum simplifies to $\frac{p_{(j+1,j^{r-1})}}{p_{(j^r)}}$. 

For $1 \leq i < r$, the sum of all contributions from the arrows $(i,j) \to (i+1,j)$, $1 \leq j \leq n-r$ simplifies using for each $j$ the Pl\"ucker relation $E^{i+1}_{i,j}$:
\[p_{i\times j}\,p_{((j+1)^i,1)}
=p_{(i-1)\times j}\,p_{(i+1)\times(j+1)}+p_{i\times(j+1)}\,p_{(j^i,1)}.\]
The sum simplifies to $\frac{p_{((n-r)^i,1)}}{p_{i \times (n-r)}}$.  

After these simplifications, the result is exactly $W$, showing the claim.  \end{proof}
\begin{rem}
This is exactly the same argument as for the usual Pl\"ucker coordinate mirror \cite[Lemma 4.17]{RietschWilliamsSchubert}.  
\end{rem}
For each Schur polynomial $s_{\lambda}(x_1,\dots,x_r)$, there is a unique polynomial $P_{\lambda}(y_1,\dots,y_r)$ (given by the second Jacobi--Trudi formula) such that 
\[s_{\lambda}(x_1,\dots,x_r)=P_{\lambda}(e_1,\dots,e_r),\]
where $e_1,\dots,e_r$ are the $r$ elementary symmetric polynomials. We can consider the locus in $\Gr(n,r)^\circ$ given by the ideal 
\[\ker(\Psi):=(p_{\lambda}-P_{\lambda}(p_{1 \times 1},\dots, p_{r \times 1}): \lambda \subset r \times (n-r));\]
we call this the \emph{Vandermonde locus} $V$ -- it is the locus where Pl\"ucker coordinates satisfy not only the Pl\"ucker relations, but also all Schur polynomial identities. 

In this section, we study how the relative critical locus of $W_{rec}$, which is a subvariety of  $T_{rec} \times \CC^r$, determines the quantum cohomology, via closure and truncation. Recall that we have defined $I_{rec}$ to be the relative Jacobi ideal of $W_{rec}$, which is an  ideal in $\CC[T_{rec} \times \CC^r].$ Write $\underline{p_{s \times 1}}=(p_{1 \times 1},\dots, p_{r \times 1})$.

\begin{thm} \label{thm:vn} As ideals in $\CC[T_{rec} \times \CC^r]$,
\[I_{rec}=(p_{i \times j}-P_{i \times j}(\underline{p_{s \times 1}}),  z_{i,n-r+1}-P_{i \times (n-r+1)}(\underline{p_{s \times 1}})/p_{(i-1) \times (n-r)}: i=1,\dots, r, j=1,\dots,n-r).\]
Moreover, \[p_{\lambda}-P_{\lambda}(p_{1 \times 1},\dots, p_{r \times 1}) \in I_{rec}\] 
for all $\lambda \subset r \times (n-r)$. 
\end{thm}
\begin{proof}   Note that as we are working over $\CC[T_{rec} \times \CC^r]$, it suffices to show that
\[F_{i,j+1}:=\frac{z_{i,j+1}}{z_{i,j}}-\frac{P_{i \times (j+1)}(\underline{p_{s \times 1}})}{p_{(i-1) \times j} z_{i,j}}\]
for $1 \leq i \leq r$ and $0 \leq j \leq n-r$ generate $I_{rec}$.  Here we use the convention that $z_{i,0}=1$, and that we have already set 
\[z_{i,j}:=\frac{p_{i \times j}}{p_{(i-1) \times (j-1)}}\]
for internal vertices. 

We can take partial derivatives with respect to internal $z_{i,j}$, by viewing it as a change-of-variables, then  re-write the result in terms of the original Pl\"ucker coordinates; the internal partial derivatives $z_{i,j} \frac{\partial W_{rec}}{\partial z_{i,j}}$ generate $I_{rec}$. 

We show that for all internal vertices $(i,j)$, $F_{i,j} \in I_{rec}$ and
\[F_{i,j+1}+z_{i,j} \frac{\partial W_{rec}}{\partial z_{i,j}} \in (F_{p,q}: (p,q) < (i,j+1))\]
in the ordering on labels $(p,q)$ given by going down the columns from left to right. 
Together, these give the required equality of ideals.

We show this claim by induction first on $j$, then $i$.  If $j=0$, there is nothing to show, as the expression simplifies to $0$. 

Suppose the statement holds for all $(p,q)<(i,j+1)$.  This means that, up to adding elements of $(F_{p,q}: (p,q) < (i,j+1))$, we can replace any Pl\"ucker coordinate expression using Schur polynomial identities, as long as these identities only involve this set of partitions. In particular, we can use the Schur polynomial identities from Lemma \ref{lem:identity}, as long as we replace $s_{\lambda}$ not in this range with $P_{\lambda}(\underline{p_{s \times 1}}).$

If $i=1$, then 
\[z_{1,j} \frac{\partial W_{rec}}{\partial z_{1,j}}=
\frac{p_{1\times j}}{p_{1\times (j-1)}}
-\frac{p_{2\times j}}{p_{1\times j}p_{1\times (j-1)}}
-\frac{z_{1,j+1}}{p_{1\times j}} \in I_{rec}.
\]
We therefore have
\[
\frac{z_{1,j+1}}{z_{1,j}}
-\left(
\frac{p_{1\times j}}{p_{1\times (j-1)}}
-\frac{p_{2\times j}}{p_{1\times j}p_{1\times (j-1)}}\right) \in I_{rec}.
\]
Using the Schur polynomial identity from  Lemma \ref{lem:identity},  up to adding elements of $(F_{p,q}: (p,q) < (1,j+1))$, this is exactly $F_{1,j+1}$. So this statement holds for $(1,j+1)$. 

The induction step is similar; suppose we have the statement for $p_{s \times (j+1)}$ for all $1 \leq s < i$ (in addition to our original induction assumption). Then computing $z_{i,j} \frac{\partial W_{rec}}{\partial z_{i,j}}$ in the general case gives
\[ \frac{p_{i \times j} p_{(i-1)\times (j-2)}}{p_{(i-1) \times (j-1)}p_{i \times (j-1)}} +\frac{p_{i \times j}p_{(i-2)\times (j-1)}}{p_{(i-1) \times (j-1)}p_{(i-1)\times j}} -\frac{p_{(i-1) \times (j-1)}p_{(i+1) \times j}}{p_{i \times j}p_{i \times (j-1)}} -\frac{z_{i,j+1}}{z_{i,j}} \in I_{rec}. \]
When $j=1$ or $i=r$, some boundary terms disappear, but the proof is the same, so we omit it. 

We can now use the $(i-1) \times (j-1)$ identity and the $i \times j$ identity from Lemma \ref{lem:identity}  and the induction hypothesis to re-write the first three terms (up to adding elements of $(F_{p,q}: (p,q) < (i,j+1))$) as
\[\frac{p_{(i-1) \times (j-1)} P_{i \times (j+1)}(\underline{p_{s \times 1}})}{p_{i \times j} p_{(i-1) \times j}}.\]

So 
\[F_{i,j+1}+z_{i,j} \frac{\partial W_{rec}}{\partial z_{i,j}} \in (F_{p,q}: (p,q) < (i,j+1))\]
and $F_{i,j+1} \in I_{rec}$. 

Hence we have the equality of ideals required. For the final statement, recall that every Pl\"ucker coordinate $p_{\lambda}$ can be expressed as a Laurent polynomial in the rectangular Pl\"ucker coordinates. Using that 
\[p_{i \times j}-P_{i \times j}(\underline{p_{s \times 1}}) \in I_{rec},\]
we can re-write the Laurent polynomial up to elements of $I_{rec}$ as an expression in the $p_{s \times 1}$. Then because every Pl\"ucker relation is also a Schur identity, it follows that this is exactly $P_{\lambda}(\underline{p_{s \times 1}})$. So  
\[p_{\lambda}-P_{\lambda}(p_{1 \times 1},\dots, p_{r \times 1})\]
is zero modulo $I_{rec}$ as desired. 
\end{proof}
 Geometrically, this means that the relative critical locus of $W_{rec}$ is contained in $V \times \CC^r$, and in fact, it is the image of the section of
 \[V \cap T_{rec} \times \CC^r \to V \cap T_{rec}\]
 given by taking $x$ to $(P_{i \times (n-r+1)}(p_{1 \times 1}(x),\dots, p_{r \times 1}(x))/p_{(i-1) \times (n-r)}(x))_{i=1}^r$ in the fiber. 

 Our next goal is to study the scheme-theoretic closure of the relative critical locus of $W_{rec}$. We show in the next theorem that this is exactly the image of this same section $V \to V \times \CC^r$. We state this algebraically. 
 
 \begin{thm} The ideal
  \[\overline{I}_{rec}:=I_{rec} \cap \CC[\Gr(n,r)^\circ \times \CC^r]\]
  is generated by 
  \begin{equation} \label{eq:lambdas} p_{\lambda}-P_{\lambda}(p_{1 \times 1},\dots, p_{r \times 1}), \lambda \subset r \times (n-r) \end{equation}
 and 
 \begin{equation} \label{eq:zs} z_{i,n-r+1}-P_{i \times (n-r+1)}(p_{1\times 1},\dots,p_{r\times 1})/p_{(i-1) \times (n-r)}, i=1,\dots, r.\end{equation}
  \end{thm}
 \begin{proof}
We let $I'$ be the ideal generated by the candidate generators; our goal is to show that $I'=\overline{I}_{rec} .$ The previous theorem shows that $I' \subset \overline{I}_{rec} $. 

Suppose $X$ is an element of $\overline{I}_{rec} $. Then we can write $X$ as a polynomial in the $p_{\lambda}$ and the $z_{i,n-r+1}$ with coefficients Laurent polynomials in the frozen variables. Up to elements of $I'$, we can assume that $X$ has no $z_{i,n-r+1}$ coordinates. Find a common denominator $A$ (which is a product of frozen coordinates), so that $AX$ is a polynomial in all Pl\"ucker coordinates. Up to elements in $I'$, we can re-write each $p_{\lambda}$ as a polynomial $X'$ in the $p_{i \times 1}$, i.e. $AX+B=X'$, for $B \in I'$ and $X' \in I_{rec}$. By the description of $I_{rec}$ in the previous theorem, $I_{rec}$ imposes only Schur polynomial identities on the Pl\"ucker coordinates. Since the elementary symmetric polynomials are algebraically independent, in fact $X'=0$. Since $A$ is invertible, we conclude that $X \in I'.$  
 
 \end{proof}
  \begin{cor} $\CC[\Gr(n,r)^\circ \times \CC^r]/\overline{I}_{rec} \cong \Lambda^\circ.$
 \end{cor}

We can now apply the truncation map to get the identification with quantum cohomology. Recall that we extend 
\[T: \CC[z_{i,n-r+1},q] \to \CC[q], z_{i,n-r+1} \mapsto \delta_{i,r} q\]
to a map 
\[T: \CC[\Gr(n,r)^\circ \times \CC^r][q] \to \CC[\Gr(n,r)^\circ][q].\]
If we view $q$ as a fixed non-zero element of $\CC$, the map $T$ can thus be viewed as restriction from $\Gr(n,r) \times \CC^r$ to the graph of the constant section $x \mapsto (0,\dots,0,q)$. 

The next theorem states (algebraically) that $\Spec(\QH^*(\Gr(n,r)))$ is isomorphic to the intersection of the image of this constant section with the image of the section $s$ above -- it follows immediately from the previous theorems and the construction of $T$. 
 \begin{thm} The following isomorphism holds:
 \[\CC[\Gr(n,r)^\circ][q]/T(\overline{I}_{rec} ) \cong\QH^*(\Gr(n,r))_{(q)}.\]
 \end{thm}
 \begin{proof}

As $T$ is a surjective map, 
\[\CC[\Gr(n,r)^\circ][q]/T(\overline{I}_{rec} ) \cong \CC[\Gr(n,r)^\circ \times \CC^r][q]/( \overline{I}_{rec} +\ker(T)).\]
As 
\[\ker(T)=(z_{i,n-r+1} -\delta_{i,r} q),\]
we can re-write
\[\overline{I}_{rec} +\ker(T)=\overline{I}_{rec} +(\delta_{i,r}q -P_{i \times (n-r+1)}(\underline{p_{s \times 1}})/p_{(i-1) \times (n-r)}: i=1,\dots,r).\]
So 
\[\CC[\Gr(n,r)^\circ \times \CC^r][q]/( \overline{I}_{rec} +\ker(T)) \cong \Lambda^\circ[q]/(s_{i \times (n-r+1)}/s_{(i-1) \times (n-r)}-\delta_{i,r} q: i=1,\dots,r).\]
By Proposition \ref{prop:altgens}, this is isomorphic to  $\QH^*(\Gr(n,r))_{(q)}.$
 \end{proof}
 
 We end this section by fully working out the $\Gr(4,2)$ example. 
 \begin{eg} \label{eg:Gr42} For $\Gr(4,2)$ the EHX superpotential $f_{rec}$ has only four critical points, instead of the expected $\binom{4}{2}=6$. If we compute the relative critical locus of $W_{rec}$, and write everything in the Pl\"ucker coordinates $p_{\yng(1)}$ and $p_{\yng(1,1)}$, we obtain two relations:
 \[p_{\yng(1)}(p_{\yng(1)}^2-2 p_{\yng(1,1)})=z_{1,3},\]
 \[\frac{p_{\yng(1,1)}^3}{p_{\yng(1)}^2-p_{\yng(1,1)}}=z_{2,3}.\]
 Solving the first equation for $p_{\yng(1,1)}$ and substituting it into the second gives a degree nine equation in $p_{\yng(1)}$, which generically has 9 solutions. That is, generically, $W_{rec}$ has nine critical points. 
 
 As $z_{1,3} \to 0$, fixing $z_{2,3} \neq 0$, two critical points approach the locus $p_{\yng(1)}=0,p_{\yng(1,1)} \neq 0 $, and three critical points approach the locus $p_{\yng(1)}=p_{\yng(1,1)}=0$.  The remaining four critical points converge to the critical points of $f_{rec}$, given by the equations
  \[p_{\yng(1,1)}^2=z_{2,3}, p_{\yng(1)}^2=2p_{\yng(1,1)}.\]

 The locus $p_{\yng(1,1)}=0$ is outside of $\Gr(4,2)^\circ$, so taking the closure of the relative critical locus in $\Gr(4,2)^\circ \times \CC^2$, we see only the two additional critical points when $p_{\yng(1)}=0, p_{\yng(1,1)} \neq 0$. These satisfy
  \[p_{\yng(1,1)}^2+q=0.\]
This gives the six expected critical points. 

It is also interesting to compare this picture with the algebraic one. The relative critical locus of $f_{rec}$ corresponds to the localization $\QH^*(\Gr(4,2))_{(q)}$ at $s_{\yng(1)}$. This Schubert class is a zero divisor in quantum cohomology, as 
\[s_{\yng(1)}(s_{\yng(2,2)}-q)=0,\]
so we cannot recover $\QH^*(\Gr(4,2))_{(q)}$ from its localization, only the algebra
\begin{equation}
\label{eq:small} \Lambda^\circ[q]/(s_{\yng(2,2)}-q, s_{\yng(2)}-s_{\yng(1,1)}).\end{equation}
 
The relative Jacobi ring  of $W_{rec}$ is the localization at $s_{\yng(1)}$ of $\Lambda^\circ[z_{1,3},z_{2,3}]/I$ where
\[I=(s_{\yng(3)}-z_{1,3},s_{\yng(3,3)}/s_{\yng(2)}-z_{2,3}).\]
However,  $\Lambda^\circ[z_{1,3},z_{2,3}]/I \cong \Lambda^\circ$, so it is an integral domain, and in particular $s_{\yng(1)}$ is not a zero divisor. So we recover $\Lambda^\circ[z_{1,3},z_{2,3}]/I$ by taking the closure of the relative critical locus, and quantum cohomology by \emph{then} setting $z_{1,3}=0, z_{2,3}=q \neq 0$. 

This works because $s_{\yng(1)}$ becomes a zero divisor only after truncating, so closure has to be done first.  Truncating then taking the closure corresponds to taking the closure of the relative critical locus of $f_{rec}$, giving only \eqref{eq:small}.
 \end{eg}

\section{Finding hidden critical points by mutation} \label{sec:mutation}
In this section, we prove that the quantum cohomology of the Grassmannian can also be recovered via mutation, rather than scheme-theoretic closure. The map $\Psi$ together with projection gives a surjective morphism
\[\overline{\Psi}: \CC[\Gr(n,r)^\circ][q] \to \Lambda^\circ[q]/I_q \cong \QH^*(\Gr(n,r))_{(q)}.\]
Our goal in this section is to show that $T(J)=\ker(\overline{\Psi}).$  This will thus show the isomorphism in Theorem \ref{thm:intro3}. 
We do this in two steps, by showing each direction of inclusion.

\subsection{Proof that $T(J) \subset \ker(\overline{\Psi})$}
We introduce  
\[\Phi:\CC[\Gr(n,r)^\circ][\mathbf z] \longrightarrow \Lambda^\circ,\]
 defined by composing $\Psi: \CC[\Gr(n,r)^\circ][\mathbf z] \to \Lambda^\circ[\mathbf z]$ with the $\Lambda^\circ$-algebra homomorphism $\Lambda^\circ[\mathbf z] \to \Lambda^\circ,$ given by
\[z_{i,n-r+1}
\mapsto
\frac{s_{i\times(n-r+1)}}{s_{(i-1)\times(n-r)}}.
\]
This morphism naturally extends to any localization where $\Psi$ is defined; see Lemma \ref{lem:psiextension}.  
\begin{lem} \label{lem:commuting} The following diagram commutes: 
\[
\begin{tikzcd}[column sep=large, row sep=large]
\CC[\Gr(n,r)^\circ][\mathbf z]
    \arrow[r,"\Psi \circ T"]
    \arrow[d,"i \circ \Phi"']
&
\Lambda^\circ[q]
    \arrow[d,"\pi"]
\\
\Lambda^\circ[q]
    \arrow[r,"\pi"']
&
\Lambda^\circ[q]/I_q
\end{tikzcd}
\]
Here $i: \Lambda^\circ \longrightarrow \Lambda^\circ[q]$ is the inclusion, and $\pi$ the natural quotient morphism. 
\end{lem}
\begin{proof}
This follows immediately from the rim-hook removal rule. 
\end{proof}

As above, rather than working with $D_{\mathcal{C}_{rec},p_{i \times j}}$, it is often easier to work with $ D^v_{i,j}=z_{i,j} \frac{\partial}{\partial z_{i,j}} W_{\mathcal{C}_{rec}}$, which satisfies:
\begin{equation} \label{eq:Dij} D^v_{i,j}:=\sum_{t(a)=(i,j)} \frac{z_{t(a)}}{z_{s(a)}}-\sum_{s(a)=(i,j)} \frac{z_{t(a)}}{z_{s(a)}},\end{equation}
The superscript $v$ indicates that this expression is simply a vertex-local arrows-in/arrows-out sum. 

By Proposition \ref{prop:ladder}, every $D_{\mathcal{C}_{rec},p_{\lambda}}$ can be written as a $\ZZ$-linear combination of the $D^v_{i,j}$ and vice versa; in particular,
\begin{equation}\label{eq:vexpansion} D_{\mathcal{C}_{rec}, p_{i \times j}}=D^v_{i,j}-D^v_{i+1,j+1}\end{equation}
when $i<r$ and $j<n-r$, and otherwise only the first term appears.

\begin{prop}\label{prop:rectangle} For any $i \times j \subseteq r \times (n-r)$,  $i \times j \neq \emptyset$, we have that $\Phi(D^v_{i,j})=0.$ That is, $\Phi(D^v_{i,j})$ are identities of Schur polynomials. In particular, for any rectangular Pl\"ucker coordinate,  $\Phi(D_{\mathcal{C}_{rec},p_\lambda})=0.$
\end{prop}
\begin{proof}
This follows from Lemma \ref{lem:identity}, as in the proof of Theorem \ref{thm:vn}. The last statement follows from \eqref{eq:vexpansion}.
\end{proof}

\begin{thm} \label{thm:inclusion}
The ideal $T(J)$ is contained in $\ker(\overline{\Psi}).$
\end{thm}
\begin{proof}
We first show that $\Phi(D_{\mathcal{C},x})=0$ for any cluster $\mathcal{C}$ and cluster variable $x \in \mathcal{C}$. We proceed by induction on the number of mutations needed to move from $\mathcal{C}_{rec}$ to $\mathcal{C}$. The base case has been shown in Proposition \ref{prop:rectangle}.  

Now suppose $\Phi(D_{\mathcal{C},x})=0$ for any cluster $m-1$ mutations away from $\mathcal{C}_{rec}$.  Suppose $\mathcal{C}'$ is obtained by mutating at $x \in \mathcal{C}$, using the exchange relation 
\[x x'=P(y: y \in \mathcal{C}-\{x\}),\]
and that $\mathcal{C}$ is $m-1$ mutations away from $\mathcal{C}_{rec}$. 

Then $W_{\mathcal{C}'}=W_{\mathcal{C}}|_{x=P/x'}.$ 
We compute $y \frac{\partial}{\partial y} W_{\mathcal{C}'}$ for $y \in \mathcal{C}'$ using the multi-variable chain rule in some sufficiently localized version of $\CC[\Gr(n,r)^\circ]$. 

If $y=x'$, then 
\[ x' \frac{\partial W_{\mathcal{C}'}}{\partial x'} =x' \frac{\partial W_{\mathcal{C}}}{\partial x}  \frac{\partial x}{\partial x'}=-x' \frac{P}{(x')^2} \frac{\partial W_{\mathcal{C}}}{\partial x}=-x \frac{\partial W_{\mathcal{C}}}{\partial x}.\]

If $y \neq x'$, then 
\[
y \frac{\partial W_{\mathcal{C}'}}{\partial y}
=
y\left(
\frac{\partial W_{\mathcal{C}}}{\partial x}
\frac{\partial (P/x')}{\partial y}
+
\frac{\partial W_{\mathcal{C}}}{\partial y}
\right)
=
\frac{y \partial P/\partial y}{P}
\left(
x\frac{\partial W_{\mathcal{C}}}{\partial x}
\right)
+
y\frac{\partial W_{\mathcal{C}}}{\partial y}.\]

We obtain that
\[D_{\mathcal{C'},x'}=-D_{\mathcal{C},x}\]
and
\begin{equation}\label{eq:mutationderivative} D_{\mathcal{C'},y}=\frac{y \partial P/\partial y}{P} D_{\mathcal{C},x}+D_{\mathcal{C},y}.\end{equation}
Therefore by the induction hypothesis, $\Phi(D_{\mathcal{C'},y})=\Phi(D_{\mathcal{C'},x'})=0.$

Recall that \[J:=\Bigl\{\sum a_{\mathcal{C},x} D_{\mathcal{C},x}: a_{\mathcal{C},x} \in \CC[\Gr(n,r)^\circ][\mathbf z] \Bigr\} \cap \CC[\Gr(n,r)^\circ][\mathbf z].\]

We can therefore conclude that $\Phi(J)=(0)$, and in particular, $\pi \circ i \circ \Phi(J)=(0)$. Here $i: \Lambda^\circ \to \Lambda^\circ[q]$  and $\pi: \Lambda^\circ[q] \to \Lambda^\circ[q]/I_q$ are respectively the natural inclusion and quotient maps. 

Using the commuting diagram from Lemma \ref{lem:commuting}, $\pi \circ i \circ \Phi=\pi \circ \Psi \circ T=\overline{\Psi} \circ T$, so
\[\overline{\Psi}(T(J))=(0),\]
as required. 
\end{proof}

\subsection{Proof that $\ker(\overline{\Psi}) \subset T(J)$}
In this section, we set $d=n-r$. 
As above, let 
\[s_{\lambda}(x_1,\dots,x_r)=P_{\lambda}(e_1,\dots,e_r).\] 

We first identify generators of $\ker(\overline{\Psi}).$ 
\begin{thm}\label{thm:gens} The kernel of $\overline{\Psi}$ is generated by 
\[p_{H_{j,k}}-P_{H_{j,k}}(p_{1 \times 1},\dots,p_{r \times 1}), 1 \leq j \leq r, 1 \leq k \leq d\]
and 
\[P_{i \times (d+1)}(p_{1 \times 1},\dots,p_{r \times 1})/p_{(i-1) \times d}-\delta_{i,r} q, 1 \leq i \leq r. \]
\end{thm}
\begin{proof} We temporarily label by $K$ the ideal generated by the elements described in the theorem statement. 
Recall that by Lemma \ref{prop:hookgens}, any Pl\"ucker coordinate can be written using Pl\"ucker relations in $\CC[p_{H_{j,k}}]_{p_{\emptyset}}$. It follows that
\[p_{\lambda}-P_{\lambda}(p_{1 \times 1},\dots,p_{r \times 1}) \in K\]
for any Pl\"ucker coordinate $p_\lambda.$
It now follows immediately from the description of $I_q$  in Proposition \ref{prop:altgens} that $\CC[\Gr(n,r)^\circ][q]/K=\QH^*(\Gr(n,r))_{(q)}.$ Since $\overline{\Psi}: \CC[\Gr(n,r)^\circ][q] \to \QH^*(\Gr(n,r))_{(q)}$ is surjective, we obtain that $K=\ker(\overline{\Psi}).$
\end{proof}

It now suffices to show that every generator in the above theorem is an element of $T(J)$. This will require special mutation sequences involving $E^i_{j,k}$ as defined in \eqref{eq:exchange}. It will be useful to have the following shorthand.  
\begin{mydef} For a rectangle $p \times q$, we call the shape formed by adjoining a length $i\geq p$ column to $p\times q$ the $i$-augmented rectangle, and denote it 
\[
(p\times q)^i.\]
That is, it is the transpose of the partition $(i,p^q).$ If $p=0$ or $q=0$, we note that $(p \times q)^i= i \times 1.$
\end{mydef}
In the proof of the main result of this section, we will want to, for fixed $i,j$, repeatedly mutate using these exchange relations. The order is illustrated in the following diagram; we will start by mutating using $E^i_{i-1,1}$, then $E^i_{i-1,2}$, all the way to $E^i_{i-1,j-1}$, then repeat with $E^i_{i-2,1},\dots,E^i_{i-2,j-1}$ and so forth. That is, we traverse the diagram below from left to right on each row, bottom to top. 
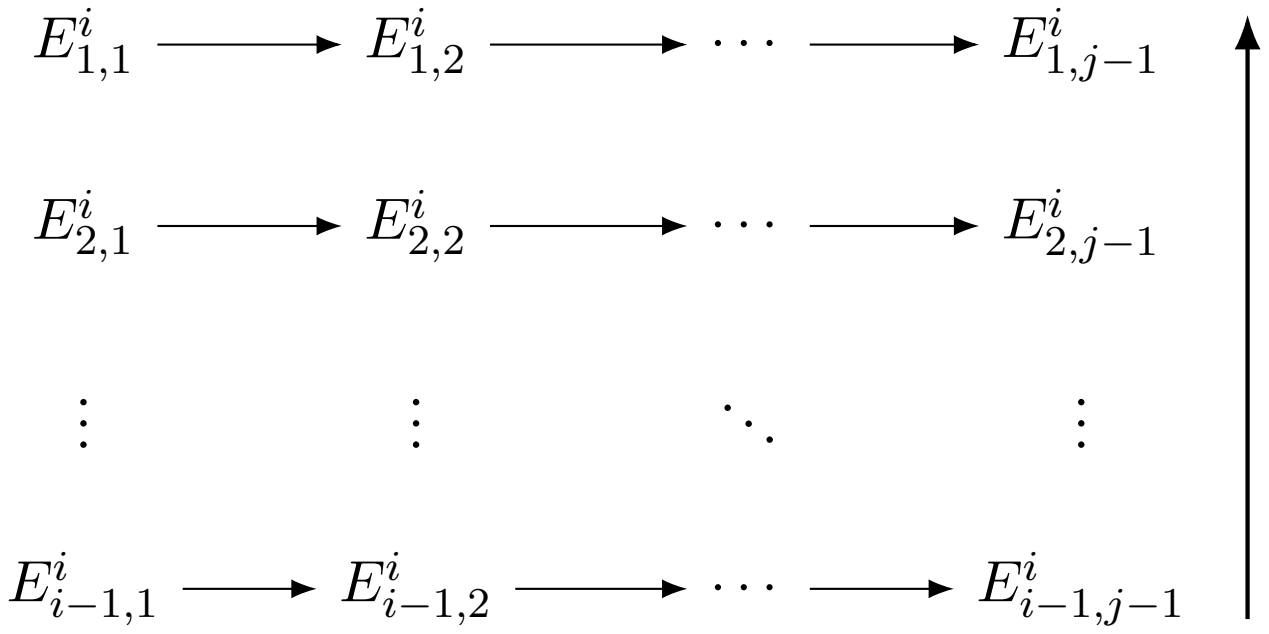
\[
\begin{tikzpicture}[
  >=Latex,
  every node/.style={font=\small}
]

\node (e11) at (0,3.6) {$E^i_{1,1}$};
\node (e12) at (2.2,3.6) {$E^i_{1,2}$};
\node (e1d) at (4.4,3.6) {$\cdots$};
\node (e1m) at (6.6,3.6) {$E^i_{1,j-1}$};

\node (e21) at (0,2.4) {$E^i_{2,1}$};
\node (e22) at (2.2,2.4) {$E^i_{2,2}$};
\node (e2d) at (4.4,2.4) {$\cdots$};
\node (e2m) at (6.6,2.4) {$E^i_{2,j-1}$};

\node at (0,1.2) {$\vdots$};
\node at (2.2,1.2) {$\vdots$};
\node at (4.4,1.2) {$\ddots$};
\node at (6.6,1.2) {$\vdots$};

\node (em1) at (0,0) {$E^i_{i-1,1}$};
\node (em2) at (2.2,0) {$E^i_{i-1,2}$};
\node (emd) at (4.4,0) {$\cdots$};
\node (emm) at (6.6,0) {$E^i_{i-1,j-1}$};

\draw[->] (e11) -- (e12);
\draw[->] (e12) -- (e1d);
\draw[->] (e1d) -- (e1m);

\draw[->] (e21) -- (e22);
\draw[->] (e22) -- (e2d);
\draw[->] (e2d) -- (e2m);

\draw[->] (em1) -- (em2);
\draw[->] (em2) -- (emd);
\draw[->] (emd) -- (emm);

\draw[->,thick]
  (7.7,-0.2) -- (7.7,3.8);

\end{tikzpicture}
\]

We call the cluster obtained after the last mutation in the entire path $\mathcal{C}_{i,j}$. If either $i = 1$ or $j = 1$, we use the convention that $\mathcal{C}_{i,j}=\mathcal{C}_{rec}.$

\begin{lem} \label{lem:validpath} This describes a valid mutation path starting with the rectangles cluster. \end{lem}
\begin{proof} 

We can perform the first mutation $E^i_{i-1,1}$ on the rectangles cluster, as all terms appearing on the right-hand side of the exchange relation are rectangular. 

The mutation $E^i_{j,k}$ for valid $i,j,k$ can only be performed on cluster $\mathcal{C}$ if it contains the rectangular Pl\"ucker coordinates $p_{j \times k}$, $p_{(j-1) \times k}$, and $p_{j \times (k+1)}$ -- i.e. the rectangles associated to the two nodes directly above (if they exist) and directly to the right of $E^i_{j,k}$. Moreover,  the cluster $\mathcal{C}$ must contain the $i$-augmented rectangles  $p_{((j+1) \times k)^i}$ and $p_{(j \times (k-1))^i}$, i.e. the $i$-augmented rectangles associated with the two nodes directly below and directly to the left of $E^i_{j,k}$, if they exist in the diagram (otherwise they are in fact rectangular). This shows inductively that the mutation path is valid. 

In particular, we note that each interior rectangle and augmented rectangle appears on the right-hand side of an $E^i_{j,k}$ at most twice as we traverse the diagram. 
\end{proof}

Fix $1 \leq i \leq r$ and $1 \leq j \leq d$, and complete the mutation sequence above for $i,j$ to produce cluster $\mathcal{C}_{i,j}$.  For each internal vertex $(s,t)$ in the ladder diagram, let $x_{s,t} \in \mathcal{C}_{i,j}$ be the cluster variable associated to $(s,t)$ (either the new Pl\"ucker coordinate exchanged for $p_{s \times t}$ if $(s,t) \in (i-1) \times (j-1)$, or $p_{s \times t}$ otherwise). 

For a fixed $(s,t)$, let $\diag(s,t)$ be the set of all vertices $(s+k,t+k)$, $k \geq 0$, in the ladder quiver.  We define
\begin{equation} \label{eq:Dijdef} \mathfrak{D}_{i,j}:=\sum_{(s,t) \in H_{i,j}} \sum_{\substack{(u,v) \in \diag(s,t), \\ \text{internal}}} D_{\mathcal{C}_{i,j},x_{u,v}}.\end{equation}
That is, it is the sum over partial derivatives in the cluster $\mathcal{C}_{i,j}$  over the partitions associated to the vertices in the following diagram:
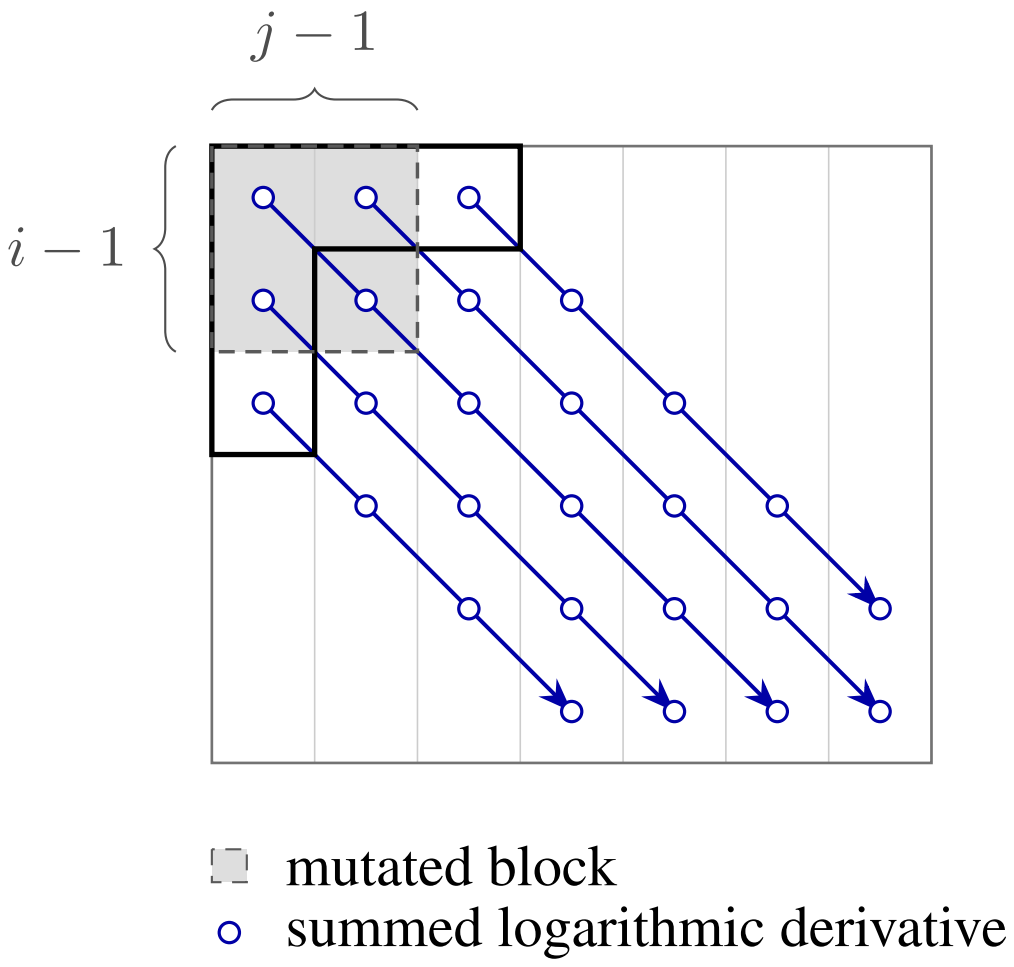
\begin{figure}[htbp] 
  \centering

\begingroup
\def\Rows{6}       
\def\Cols{7}       
\def\HookHeight{3} 
\def\HookWidth{3}  

\begin{tikzpicture}[
  x=6.8mm,y=-6.8mm,
  >=Stealth,
  diag/.style={draw=blue!65!black,line width=.75pt},
  term/.style={
    circle,fill=white,draw=blue!65!black,
    line width=.6pt,inner sep=1.35pt
  },
  every node/.style={font=\small}
]
  \pgfmathtruncatemacro{\BlockHeight}{\HookHeight-1}
  \pgfmathtruncatemacro{\BlockWidth}{\HookWidth-1}

  \fill[black!13]
    (0,0) rectangle (\BlockWidth,\BlockHeight);
  \draw[step=1,black!20,line width=.3pt]
    (0,0) grid (\Cols,\Rows);
  \draw[black!55,line width=.5pt]
    (0,0) rectangle (\Cols,\Rows);

  \foreach \b in {1,...,\HookWidth} {
    \pgfmathtruncatemacro{\Last}{min(\Rows-1,\Cols-\b)}
    \ifnum\Last>0
      \draw[diag,->] (\b-.5,.5) -- ++(\Last,\Last);
    \fi
    \foreach \t in {0,...,\Last} {
      \node[term] at (\b+\t-.5,\t+.5) {};
    }
  }

  \ifnum\HookHeight>1
    \foreach \a in {2,...,\HookHeight} {
      \pgfmathtruncatemacro{\Last}{min(\Rows-\a,\Cols-1)}
      \ifnum\Last>0
        \draw[diag,->] (.5,\a-.5) -- ++(\Last,\Last);
      \fi
      \foreach \t in {0,...,\Last} {
        \node[term] at (\t+.5,\a+\t-.5) {};
      }
    }
  \fi

  \draw[black,line width=1pt]
    (0,0) -- (\HookWidth,0) -- (\HookWidth,1)
    -- (1,1) -- (1,\HookHeight)
    -- (0,\HookHeight) -- cycle;

  \draw[black!65,densely dashed,line width=.65pt]
    (0,0) rectangle (\BlockWidth,\BlockHeight);

  \draw[decorate,decoration={brace,amplitude=4pt},black!70]
    (0,-.35) -- (\BlockWidth,-.35)
    node[midway,above=5pt] {$j-1$};
  \draw[decorate,decoration={brace,amplitude=4pt},black!70]
    (-.35,\BlockHeight) -- (-.35,0)
    node[midway,left=5pt] {$i-1$};

  \begin{scope}[shift={(0,\Rows+1)}]
    \fill[black!13] (0,-.16) rectangle (.34,.16);
    \draw[black!65,densely dashed]
      (0,-.16) rectangle (.34,.16);
    \node[anchor=west] at (.5,0) {mutated block};
    \node[term] at (.17,.65) {};
    \node[anchor=west] at (.5,.65)
      {summed logarithmic derivative};
  \end{scope}
\end{tikzpicture}
  
\endgroup
  \caption{The summands of $\mathfrak{D}_{i,j}$.}
\label{fig:range}
\end{figure}

The following theorem shows that this complicated sum simplifies dramatically. As the proof of this result and its corollary involves a significant amount of combinatorics, we delay it until \S \ref{sec:proof}.
\begin{thm}\label{thm:combo}  Let $1 \leq i \leq r$, and $1 \leq j \leq d-1$. Then 
\[p_{H_{i,j}} \mathfrak{D}_{i,j}=p_{j} p_{i \times 1}-p_{H_{i,j+1}}-p_{H_{i+1,j}} \in J.\]
Note that when $i=r$, we take the convention that $p_{H_{r+1,j}}=0$.
\end{thm}
\begin{cor} \label{cor:combo} For $1 \leq i \leq r$,
\[z_{i,d+1}-P_{i \times (d+1)}(p_{1 \times 1},\dots, p_{r \times 1})/p_{(i-1) \times d} \in J.\]
\end{cor}
 We now show how these results give that $\ker(\overline{\Psi}) \subset T(J)$, allowing us to complete the proof of the mutation theorem. 

\begin{thm} \label{thm:mutationthm} There is an isomorphism
\[\CC[\Gr(n,r)^\circ][q]/T(J) \cong \QH^*(\Gr(n,r))_{(q)}.\]
\end{thm}
\begin{proof} Recall that 
\[\CC[\Gr(n,r)^\circ][q]/\ker(\overline{\Psi}) \cong \QH^*(\Gr(n,r))_{(q)},\]
and by Theorem \ref{thm:inclusion}, $T(J) \subset \ker(\overline{\Psi}).$ It therefore suffices to show that every generator of $\ker(\overline{\Psi})$ identified in Theorem \ref{thm:gens} is an element of $T(J)$. 

We first show by induction on $j$ that for $1 \leq i \leq r, 1 \leq j \leq d$,
\[p_{H_{i,j}}-P_{H_{i,j}}(p_{1 \times 1},\dots,p_{r \times 1}) \in J.\]
When $j=1$, this follows immediately, as the difference is just $0$. For the induction step for $j$, note that Theorem \ref{thm:combo} gives
\[-p_{H_{i,j}} \mathfrak{D}_{i,j}=p_{H_{i,j+1}}-p_{j} p_{i \times 1}+p_{H_{i+1,j}} \in J.\]
Note that 
\[P_{H_{i,j+1}}=P_{j} P_{i \times 1}-P_{H_{i+1,j}},\]
as this is a Schur polynomial identity. By the induction hypothesis, every partition appearing in this equation other than $H_{i,j+1}$ satisfies $p_\lambda-P_\lambda \in J$, so it follows that 
\[p_{H_{i,j+1}}-P_{H_{i,j+1}} \in J.\]
Clearly this implies that 
\[p_{H_{i,j+1}}-P_{H_{i,j+1}} \in T(J).\]

Corollary \ref{cor:combo} gives that 
\[P_{i \times (d+1)}(p_{1 \times 1},\dots,p_{r \times 1})/p_{(i-1) \times d}-\delta_{i,r} q \in T(J), 1 \leq i \leq r. \]
This concludes the proof. 
\end{proof}

Before proving Theorem \ref{thm:combo}, we briefly describe the connection between the mutations appearing here and cyclic shifts.

\begin{mydef} For a Pl\"ucker coordinate $p_J$, $J \subset \{1,\dots,n\}$, define $\Sh^i(p_J)$ to be obtained by applying the cyclic permutation $(r-i+1,\dots,n)$ to the elements of $J$. We call this operation $i$-cyclic shifting. 
\end{mydef}
\begin{cor} \label{cor:cyclic}  $\mathcal{C}_{i,j}$ is obtained from the rectangles cluster by $i$-cyclically shifting some of the Pl\"ucker coordinates; i.e. it is the cluster
\[\{p_{s \times t}: \text{$i \leq s \leq r$ or $j \leq t \leq d$} \} \cup \{\Sh^i(p_{s \times t}): 1 \leq s < i, 1 \leq t <j\}.\]
\end{cor}
\begin{proof}
At the end of the path, the new cluster consists of all rectangular Pl\"ucker coordinates for rectangles $k \times l$ satisfying $i \leq k \leq r$ or $j \leq l \leq d$, and $i$-augmented Pl\"ucker coordinates for all rectangles $1 \leq k <i, 1 \leq l < j.$ The $i$-augmented Pl\"ucker coordinates are obtained from the usual rectangular ones by taking $p_J$ and replacing $J$ with its $i$-cyclic shift. 
\end{proof}

\section{Proof of Theorem \ref{thm:combo}} \label{sec:proof}
In this section, we prove Theorem \ref{thm:combo} and Corollary \ref{cor:combo}; that is, we study $\mathfrak{D}_{i,j}$ defined in \eqref{eq:Dijdef}. 
For the rest of the section, we fix $1 \leq i \leq r$ and $1 \leq j \leq d$. 

We first describe $\mathfrak{D}_{i,j}$ as a weighted sum of paths. We will need some extra notation to do this. For $1 \leq s <i$ and $1 \leq t <j$,
set 
\[
\alpha_{s,t}
=
\frac{
p_{s\times(t+1)}\,p_{(s\times(t-1))^i}
}{
p_{s\times t}\,p_{(s\times t)^i}
},
\qquad
\beta_{s,t}
=
\frac{
p_{(s-1)\times t}\,p_{((s+1)\times t)^i}
}{
p_{s\times t}\,p_{(s\times t)^i}
}.
\]
By \eqref{eq:exchange},
\[\alpha_{s,t}+\beta_{s,t}=1.\]
We will extend these definitions to the boundary as follows. For $1 \leq t <j$,
\[\alpha_{0,t}=1, \beta_{0,t}=0,\alpha_{i,t}=1, \beta_{i,t}=0.\]
For $0 \leq s \leq i$, set
\[\alpha_{s,0}=0, \beta_{s,0}=1, \alpha_{s,j}=0, \beta_{s,j}=1.\]
These are defined so that \[\alpha_{s,t}+\beta_{s,t}=1\] still holds.

We consider a variation of the ladder quiver with vertices $(s,t)$ for $(s,t) \in i \times j$, which we call the \emph{coefficient quiver}. For $1 \leq s <i$ and $1 \leq t < j$, we add an arrow labeled by $\alpha_{s,t}$ from $(s,t) \to (s,t+1)$. For $1 < s < i$ and $1 \leq t < j$, we add an arrow from $(s,t)$ to $(s-1,t)$ labeled by $\beta_{s,t}$.  We call the vertices $(s,j)$ and $(i,t)$ the boundary vertices, and denote the set  of boundary vertices by $B$.  
\begin{eg} We draw the coefficient quiver in the case where $i=3$ and $j=4$. The vertex $(s,t)$ is placed in the $s^{th}$ row and $t^{th}$ column, and we shade the boundary vertices. 
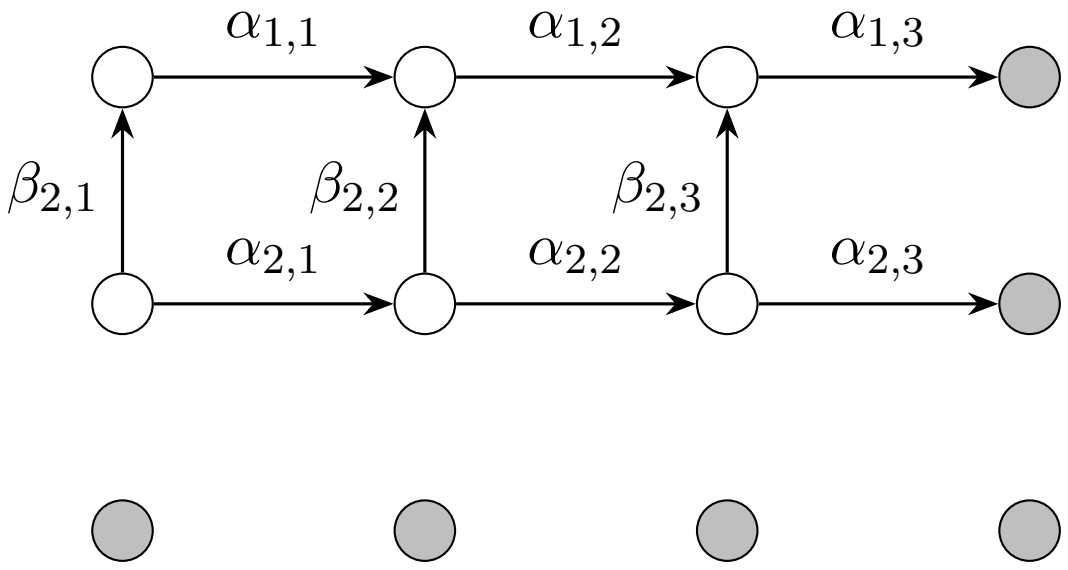
\[
\begin{tikzpicture}[
  >=Stealth,
  vertex/.style={
    circle,draw,fill=white,
    minimum size=4mm,inner sep=0pt
  },
  boundary/.style={vertex,fill=black!25},
  edge/.style={->,semithick},
  every node/.style={font=\small}
]
  \def\I{3}
  \def\J{4}
  \pgfmathtruncatemacro{\LastRow}{\I-1}
  \pgfmathtruncatemacro{\LastCol}{\J-1}

  \foreach \s in {1,...,\I} {
    \foreach \t in {1,...,\J} {
      \def\VertexStyle{vertex}
      \ifnum\s=\I\relax
        \def\VertexStyle{boundary}
      \fi
      \ifnum\t=\J\relax
        \def\VertexStyle{boundary}
      \fi
      \node[\VertexStyle] (v-\s-\t) at (2*\t,-1.5*\s) {};
    }
  }

  \foreach \s in {1,...,\LastRow} {
    \foreach \t in {1,...,\LastCol} {
      \pgfmathtruncatemacro{\NextCol}{\t+1}
      \draw[edge] (v-\s-\t)
        -- node[above] {$\alpha_{\s,\t}$} (v-\s-\NextCol);
    }
  }

  \ifnum\I>2\relax
    \foreach \s in {2,...,\LastRow} {
      \foreach \t in {1,...,\LastCol} {
        \pgfmathtruncatemacro{\PrevRow}{\s-1}
        \draw[edge] (v-\s-\t)
          -- node[left] {$\beta_{\s,\t}$} (v-\PrevRow-\t);
      }
    }
  \fi
\end{tikzpicture}
\]
\end{eg}

For a path $\mathcal{P}$ from $(s,t) \to (u,v)$ in the coefficient quiver, we let $C_{\mathcal{P}}$ be the product of the labels of the arrows in the path. By convention, we set $C_{v \to v}=1$ for the trivial path from a vertex to itself. Fix a vertex $(s,t)$ in the coefficient quiver. Let 
\[C_{s,t}= \sum_{v \in B} \sum_{\substack{\text{path $\mathcal{P}$} \\ (s,t) \to v }} C_{\mathcal{P}}.\]
Note that for $(s,t) \in B$, $C_{s,t}=1$, as only the trivial path contributes. 
\begin{eg} Continuing the example above,
\[C_{2,2}=\alpha_{2,2} \alpha_{2,3}+\alpha_{2,2} \beta_{2,3} \alpha_{1,3}+\beta_{2,2} \alpha_{1,2}\alpha_{1,3}.\] 
\end{eg}
\begin{thm} The following sum of logarithmic derivatives in the cluster chart $\mathcal{C}_{i,j}$  can be expressed in terms of logarithmic derivatives in the cluster chart $\mathcal{C}_{rec}$ using path sums of the coefficient quiver. More precisely:
\[ \sum_{(u,v) \in i \times j} D_{\mathcal{C}_{i,j},x_{u,v}}=\sum_{(s,t) \in i \times j} C_{s,t} D_{\mathcal{C}_{rec},p_{s \times t}}.
\]
\end{thm}
\begin{proof} 
Note that if $i=1$ or $j=1$, there are no mutations, and only boundary vertices, and the statement is trivial. We now assume $i>1$ and $j>1$.  

For $(s,t) \in (i-1) \times (j-1)$, write $\mathcal{C}(s,t)$ for the cluster obtained right before using the exchange relation $E^i_{s,t}$. We set $\mathcal{C}(i,t)=\mathcal{C}_{rec}$. For $1 \leq s <i$, set $\mathcal{C}(s,j)$ to be the cluster after completing mutation exchange $E^i_{s,j-1}$, and set $\mathcal{C}(s,0)=\mathcal{C}(s+1,j).$

For any $(s,t) \in i \times j$, define $G_{s,t}=D_{\mathcal{C}(s,t),p_{s \times t}}$. Our first goal is to show that 
\begin{equation}\label{eq:Gst} G_{s,t}=\sum_{\substack{\text{path $\mathcal{P}$}  \\ t(\mathcal{P})=(s,t)}} C_{\mathcal{P}} D_{\mathcal{C}_{rec},p_{s(\mathcal{P})}}.\end{equation}
We include the trivial path $(s,t) \to (s,t)$ in this sum. We show the claim by starting from the bottom left corner in $i \times j$ and moving from left to right across each row, from the bottom row to the top. It is easy to see that the statement holds for all $s=i$, as well as $(i-1,1)$. 

For any $(s,t) \in (i-1) \times (j-1)$, we can use the chain rule as in Theorem \ref{thm:inclusion} to write 
\[G_{s,t}=D_{\mathcal{C}(s,t-1),p_{s \times t}}+\alpha_{s,t-1} D_{\mathcal{C}(s,t-1),p_{s \times (t-1)}}.\]
We can also compute that
\[D_{\mathcal{C}(s,t-1),p_{s \times t}}=D_{\mathcal{C}(s+1,t),p_{s \times t}}+\beta_{s+1,t} D_{\mathcal{C}(s+1,t),p_{(s+1) \times t}}.\]
These equations hold even when $t=1$ and $s=i-1$, as we have set $\alpha_{s,0}=\beta_{i,t}=0$.  Note that 
\[D_{\mathcal{C}(s+1,t),p_{s \times t}}=D_{\mathcal{C}_{rec},p_{s \times t}},\]
so by induction, we therefore have
\[G_{s,t}=D_{\mathcal{C}_{rec},p_{s \times t}}+\alpha_{s,t-1} G_{s,t-1}+\beta_{s+1,t} G_{s+1,t}=\sum_{\text{path $\mathcal{P}$ to $(s,t)$}} C_{\mathcal{P}} D_{\mathcal{C}_{rec},p_{s(\mathcal{P})}}.\]
Similar reasoning gives that for $1 \leq s <i$, 
\[G_{s,j}=D_{\mathcal{C}(s,j-1),p_{s \times j}}+\alpha_{s,j-1} D_{\mathcal{C}(s,j-1),p_{s \times (j-1)}}=D_{\mathcal{C}_{rec},p_{s \times j}}+\alpha_{s,j-1} G_{s,j-1},\]
so by induction
\[G_{s,j}=\sum_{\text{path $\mathcal{P}$ to $(s,j)$}} C_{\mathcal{P}} D_{\mathcal{C}_{rec},p_{s(\mathcal{P})}}.\]
For each $(s,t) \in i \times j$, we now compute $D_{\mathcal{C}_{i,j},x_{s,t}}$. We have to be careful about cases. The usual chain rule computations give:

 \noindent\textit{Case 1: \(s=i, t>1\).}
\[D_{\mathcal{C}_{i,j},x_{i,t}}=G_{i,t}+\beta_{i-1,t-1} G_{i-1,t-1}.\]

\noindent\textit{Case 2: \(s=i, t=1\).}
\[D_{\mathcal{C}_{i,j},x_{i,1}}=G_{i,1}+\sum_{u=1}^{i-1}\alpha_{u,1} G_{u,1}.\]

\noindent\textit{Case 3: \(1 \leq s<i, 1 \leq t < j\).}
\[D_{\mathcal{C}_{i,j},x_{s,t}}=-G_{s,t}+\alpha_{s,t+1} G_{s,t+1}+\beta_{s-1,t} G_{s-1,t}.\]

\noindent\textit{Case 4: \(1 \leq s<i, t=j\).}
\[D_{\mathcal{C}_{i,j},x_{s,j}}=G_{s,j}.\]

The quantity we are trying to compute
\[ \sum_{(u,v) \in i \times j} D_{\mathcal{C}_{i,j},x_{u,v}}\]
is obtained by summing over all $(u,v) \in i \times j$, which all appear in one of these cases. Using the identity $\alpha_{s,t}+\beta_{s,t}=1$, many terms cancel, and the only ones that remain are
\[\sum_{(s,t) \in B} G_{s,t}.\]
Expanding each $G_{s,t}$ using \eqref{eq:Gst}, we obtain
\[\sum_{(s,t) \in i \times j} C_{s,t} D_{\mathcal{C}_{rec},p_{s \times t}},\]
as desired.
\end{proof}

We define the \emph{range} of $\mathfrak{D}_{i,j}$ to be all vertices, external and internal, in $\diag(s,t)$ for some $(s,t) \in H_{i,j}$. This is slightly larger than the area illustrated in Figure \ref{fig:range}, but it agrees on the internal vertices. 
Extend the definition of $C_{s,t}$ beyond $i \times j$ by setting $C_{s,t}=1$ if $(s,t)$ lies in the range of $\mathfrak{D}_{i,j}$, and $0$ otherwise, and set $C_{0,t}=C_{-1,t}=C_{s,0}=0$ for all $s$. 

For the next stage of the computation of $\mathfrak{D}_{i,j}$, we use the theorem above to re-write it as a sum of contributions associated to certain arrows in the ladder quiver. 
For an arrow $a$, recall that $a$ is associated to one monomial in $W_{rec}$, which is $z_{t(a)}/z_{s(a)}$ (which we expand using the definition of $z_{s,t}=p_{s \times t}/p_{(s-1)\times (t-1)}$ for internal $(s,t)$). 

Fix an arrow in the ladder quiver, say $a:(u,v) \to (s,t)$. Then we define
\[A_{a}:=C_{s,t}-C_{s-1,t-1}-C_{u,v}+C_{u-1,v-1}.\]

\begin{cor} \label{cor:arrowsum}
\[\mathfrak{D}_{i,j}=\sum_{\substack{
  s(a)   \text{ or } t(a) \\
\in i \times j
}} A_{a} \frac{z_{t(a)}}{z_{s(a)}}.\]
\end{cor}
\begin{proof}
First note that for any internal $(u,v) \in \diag(s,t)$ for some $(s,t) \in H_{i,j}$, if $(u,v) \not \in i \times j$, then 
\[D_{\mathcal{C}_{i,j},x_{u,v}}=D_{\mathcal{C}_{rec},p_{u\times v}}.\]
This follows as $p_{u \times v}$ does not appear in any exchange relation in the mutation sequence. 
Thus, by the theorem above, 
\[\mathfrak{D}_{i,j}=\sum_{(s,t) \in i \times j} C_{s,t} D_{\mathcal{C}_{rec},p_{s \times t}}+\sum_{(u,v)} D_{\mathcal{C}_{rec},p_{u\times v}}.\]
Here the second sum is over all $(u,v)$ as above. We can compute this arrow summand by arrow summand. For any  arrow with neither source nor target in the range of $\mathfrak{D}_{i,j}$, the contribution is $0$. 

In fact, this is also true for \emph{any} arrow whose source and target lie outside the $i \times j$ grid. Fix such an arrow, and let $a: (u,v) \to (s,t)$. Note that $(u,v)$ is in the range of $\mathfrak{D}_{i,j}$ exactly when $(u-1,v-1)$ is, and same for $(s,t)$. Since $D_{\mathcal{C}_{rec},p_{p \times q}}$ appears with coefficient $1$ in $\mathfrak{D}_{i,j}$ when $(p,q)$ is internal and in the range of $\mathfrak{D}_{i,j}$, but $(p,q) \not \in (i-1) \times (j-1)$, the coefficient of the monomial corresponding to the arrow in $\mathfrak{D}_{i,j}$ thus cancels. 

The coefficient of any other arrow is then exactly $A_a$, by the theorem above. The conventions for external vertices are chosen so that $A_a$ is also correct in edge cases. 
\end{proof}
In the next theorem, we will use the following Pl\"ucker identity:
\begin{equation}\label{eq:shiftedplucker}
p_{(t^s,1^{i-s})} p_{(j,t^s,1^{i-s-1})}=p_{((t-1)^{s},1^{i-s})} p_{(j,(t+1)^{s},1^{i-s-1})}+p_{(t^{s+1},1^{i-s-1})}p_{(j,t^{s-1},1^{i-s})}, \hspace{4mm} 1 \leq s<i, 2 \leq t <j .
\end{equation}
This is obtained by taking the transpose of $E^{j-1}_{t-1,s}$ and then taking the $i^{th}$ cyclic shift.
\begin{thm}\label{thm:othersum} For $1 \leq t \leq j-1$, $1 \leq s \leq i-1$, 
\[
1-C_{s,t}
=
\frac{p_{(j,(t+1)^s,1^{i-s-1})}}
     {p_{s\times t}\,p_{H_{i,j}}}.
\]\end{thm}
\begin{proof}
Observe that we can add $\beta_{1,t}$ to the coefficient quiver, by thinking of this as labeling an arrow $(1,t) \to (0,t)$, for $1 \leq t <j$. If we consider the $(0,t)$ as boundary vertices as well, it is easy to see by induction that the weighted sum of all paths out of $(s,t)$ to a boundary vertex is $1$. If we let $C_{s,t}'$ denote the weighted sum of paths from $(s,t)$ to a boundary vertex of the form $(0,u)$, then we have  that $C_{s,t}+C_{s,t}'=1$.  Thus 
\[1-C_{i-1,t}=C_{i-1,t}'.\]
We'll prove the statement by induction on $t$, starting with $t=j-1$. In this case, 
\[C'_{s,j-1}=\prod_{k=1}^{s} \beta_{k,j-1}=\frac{p_{((s+1) \times (j-1))^i}}{p_{s \times (j-1)} p_{H_{i,j}}},\]
as the $\beta_{k,j-1}$ telescope. This agrees with the required formula.
Suppose the statement holds for $t=k+1,\dots,j-1$. We use induction on $s$ now, and consider the case $s=1$.
\[C'_{1,k}=\beta_{1,k}+\alpha_{1,k} C'_{1,k+1}=\frac{p_{(2 \times k)^i}}{p_{1\times k}\,p_{(1\times k)^i}}
+\frac{p_{ 1\times(k+1)}\,p_{(1 \times(k-1))^i}}{p_{1 \times k}\,p_{(1\times k)^i}}\frac{p_{(j,k+2,1^{i-2})}}{p_{1 \times (k+1)}\,p_{H_{i,j}}}.\]
We can re-write this as
\[\frac{1}{p_{1\times k}\,p_{(1\times k)^i}p_{H_{i,j}}}({p_{((k+1)^2,1^{i-2})} p_{(j,1^{i-1})}}
+{p_{(k,1^{i-1})}}{p_{(j,k+2,1^{i-2})}} )=\frac{p_{(k+1,1^{i-1})} p_{(j,k+1,1^{i-2})}}{p_{1\times k}\,p_{(1\times k)^i}p_{H_{i,j}}}=\frac{p_{(j,k+1,1^{i-2})}}{p_{1\times k}p_{H_{i,j}}},\]
where we have used the Pl\"ucker relation \eqref{eq:shiftedplucker} with $s=1,t=k+1$.
The induction step is similar: for $s \geq 2$, expanding
\[C'_{s,k}=\alpha_{s,k} C'_{s,k+1}+\beta_{s,k} C'_{s-1,k}\]
using the induction hypothesis gives
\[\frac{1}{p_{s\times k}\,p_{(s\times k)^i}p_{H_{i,j}}}({p_{(s\times(k-1))^i}}{p_{(j,(k+2)^s,1^{i-s-1})}}
+{p_{((s+1)\times k)^i}} {p_{(j,(k+1)^{s-1},1^{i-s})}}),\]
which can be simplified using the $(s,k+1)$ shifted Pl\"ucker relation from \eqref{eq:shiftedplucker} to
\[\frac{p_{((k+1)^s,1^{i-s})} p_{(j,(k+1)^s,1^{i-s-1})}}{p_{s\times k}\,p_{(s\times k)^i}p_{H_{i,j}}}=\frac{p_{(j,(k+1)^s,1^{i-s-1})}}{p_{s\times k}p_{H_{i,j}}}.
\]

\end{proof}

Our strategy to prove Theorem \ref{thm:combo} will be to use Corollary \ref{cor:arrowsum}, and separate the sum into  rows of vertical arrows and columns of horizontal arrows, as illustrated in orange and blue respectively below:  
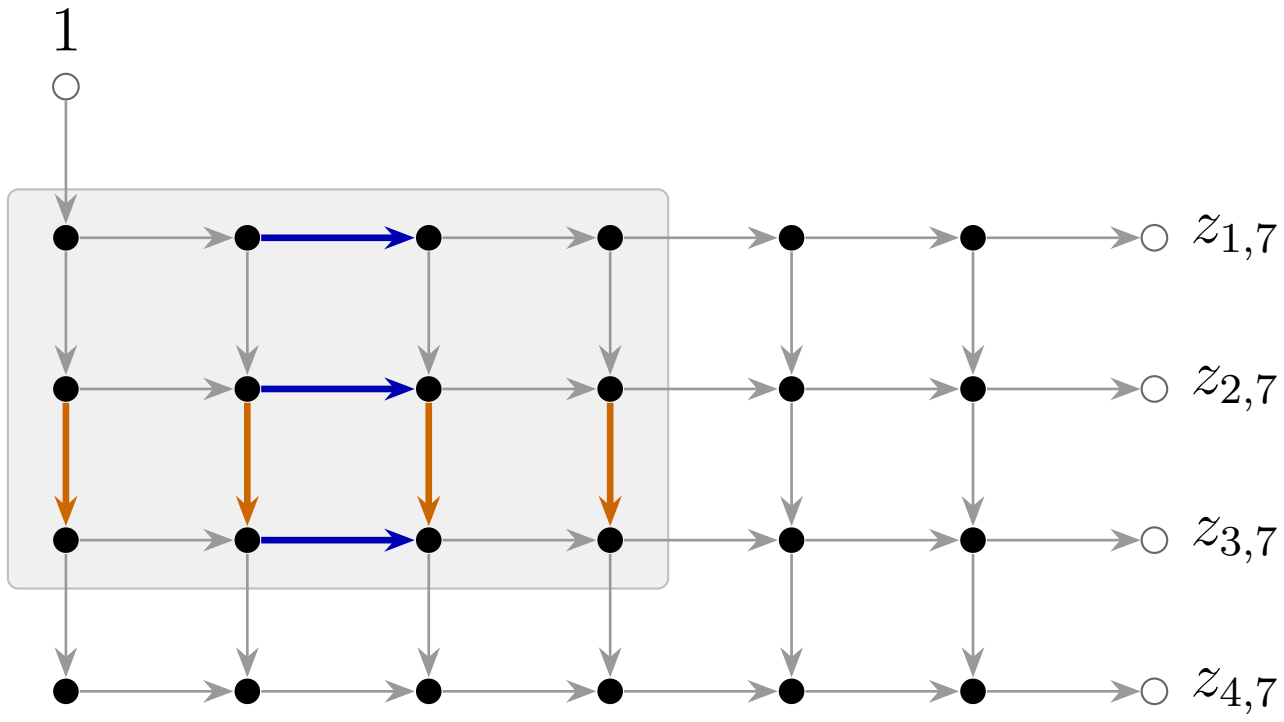
\[
\begin{tikzpicture}[
  x=1.2cm,y=1cm,
  >={Stealth[length=2mm]},
  vertex/.style={circle,fill=black,inner sep=1.7pt},
  exterior/.style={
    circle,draw=black!60,fill=white,inner sep=1.7pt
  },
  ladder arrow/.style={->,draw=black!40,line width=.5pt},
  horizontal highlight/.style={draw=blue!70!black,line width=1.25pt},
  vertical highlight/.style={draw=orange!80!black,line width=1.25pt}
]
  \filldraw[fill=black!6,draw=black!25,rounded corners=2pt]
    (-.32,.32) rectangle (3.32,-2.32);

  \foreach \row in {1,...,4} {
    \foreach \col in {1,...,6} {
      \node[vertex] (v-\row-\col) at ({\col-1},{1-\row}) {};
    }
  }

  \node[exterior,label=above:{$1$}] (v-in) at (0,1) {};
  \foreach \row in {1,...,4} {
    \node[exterior,label=right:{$z_{\row,7}$}]
      (v-\row-7) at (6,{1-\row}) {};
  }
  \draw[ladder arrow] (v-in) -- (v-1-1);

  \foreach \row in {1,...,4} {
    \foreach \col/\nextcol in {1/2,3/4,4/5,5/6,6/7} {
      \draw[ladder arrow] (v-\row-\col) -- (v-\row-\nextcol);
    }
  }
  \foreach \row in {1,2,3} {
    \draw[ladder arrow,horizontal highlight]
      (v-\row-2) -- (v-\row-3);
  }
  \draw[ladder arrow] (v-4-2) -- (v-4-3);

  \foreach \col in {1,...,6} {
    \draw[ladder arrow] (v-1-\col) -- (v-2-\col);
    \draw[ladder arrow] (v-3-\col) -- (v-4-\col);
  }
  \foreach \col in {1,...,4} {
    \draw[ladder arrow,vertical highlight]
      (v-2-\col) -- (v-3-\col);
  }
  \foreach \col in {5,6} {
    \draw[ladder arrow] (v-2-\col) -- (v-3-\col);
  }
\end{tikzpicture}
\]
In the above example (where $r=4,d=6$ and $i=3,j=4$), there are four contributing columns of arrows, and three contributing rows of arrows, to the sum in Corollary \ref{cor:arrowsum}. 

We now prove some preliminary results that will be useful to prove Theorem \ref{thm:combo}.  
\begin{lem}\label{lem:Cprops}The following relations hold for $0 \leq s <i$ and $1 \leq t < j$: 
\[C_{s+1,t+1}-C_{s+1,t}=\beta_{s+1,t}(C_{s+1,t+1}-C_{s,t}),\]
\[C_{s+1,t}-C_{s,t}=\alpha_{s+1,t}(C_{s+1,t+1}-C_{s,t}).\]
\end{lem}
\begin{proof}
Note that 
\[C_{s+1,t}=\alpha_{s+1,t} C_{s+1,t+1}+\beta_{s+1,t} C_{s,t}=(1-\beta_{s+1,t})C_{s+1,t+1}+\beta_{s+1,t} C_{s,t}.\]
Plugging this into the left hand side of the first equation, we obtain the desired equation.
For the second equation, we use that
\[C_{s+1,t}=\alpha_{s+1,t} C_{s+1,t+1}+\beta_{s+1,t} C_{s,t}=\alpha_{s+1,t} C_{s+1,t+1}+(1-\alpha_{s+1,t})C_{s,t}.\]
 
\end{proof}

\begin{prop} \label{prop:obscure} For $1\leq s < i$, and $1 \leq t <j$, 
\[\alpha_{s,t} A_{(s,t) \to (s,t+1)}+\frac{\beta_{s,t}}{\beta_{s,t-1}}(C_{s,t-1}-C_{s,t})=C_{s-1,t-1}-C_{s-1,t},\]
and
\[\beta_{s,t} A_{(s,t+1) \to (s+1,t+1)} +\frac{\alpha_{s,t}}{\alpha_{s+1,t}}(C_{s+1,t}-C_{s,t})=C_{s+1,t+1}-C_{s,t+1}.\]
\end{prop}
\begin{proof}
We expand $A_{(s,t) \to (s,t+1)}$ and write the left hand side in the first equation as
\[\alpha_{s,t} (C_{s,t+1}-C_{s-1,t})+\alpha_{s,t}(C_{s-1,t-1}-C_{s,t})+\frac{\beta_{s,t}}{\beta_{s,t-1}}(C_{s,t-1}-C_{s,t}).\]
Using the lemma, we can re-write the first and third summands as
\[(C_{s,t}-C_{s-1,t})+\alpha_{s,t}(C_{s-1,t-1}-C_{s,t})+\beta_{s,t}(C_{s-1,t-1}-C_{s,t}).\]
We can then combine the second and third summands to obtain
\[(C_{s,t}-C_{s-1,t})+(C_{s-1,t-1}-C_{s,t})=C_{s-1,t-1}-C_{s-1,t},\]
where we have used $\alpha_{s,t}+\beta_{s,t}=1$. The first statement then follows. 

The argument for the second statement is similar. 
\end{proof}

\begin{cor} \label{cor:vanishing}Fix $1 \leq t <j.$ Then 
\[\sum_{s=1}^{i} A_{(s,t) \to (s,t+1)} \frac{z_{s,t+1}}{z_{s,t}}=0.\]
Fix $1 \leq s < i.$ Then
\[\sum_{t=1}^{j} A_{(s,t) \to (s+1,t)} \frac{z_{s+1,t}}{z_{s,t}}=0.\]
\end{cor}
\begin{proof}
We first look at a column of horizontal arrows. Fix $1 \leq t <j$. 
We show by induction that
\[\sum_{s=k}^{i} A_{(s,t) \to (s,t+1)} \frac{z_{s,t+1}}{z_{s,t}}=(C_{k-1,t-1}-C_{k-1,t})\frac{z_{k,t+1}}{\alpha_{k,t} z_{k,t}}.\]
When $k=i$, this follows from 
\[A_{(i,t) \to (i,t+1)}\frac{z_{i,t+1}}{\alpha_{i,t} z_{i,t}}=(C_{i-1,t-1}-C_{i-1,t})\frac{z_{i,t+1}}{\alpha_{i,t} z_{i,t}},\]
as $C_{i,t+1}=C_{i,t}=\alpha_{i,t}=1.$
Then for any $k$, we can write by induction that
\[\sum_{s=k}^{i} A_{(s,t) \to (s,t+1)} \frac{z_{s,t+1}}{z_{s,t}}=(C_{k,t-1}-C_{k,t})\frac{z_{k+1,t+1}}{\alpha_{k+1,t} z_{k+1,t}}+A_{(k,t) \to (k,t+1)}\frac{z_{k,t+1}}{z_{k,t}}.\]
It is easy to verify that 
\begin{equation} \label{eq:induct} \frac{z_{k+1,t+1}}{z_{k+1,t}}=\frac{\alpha_{k+1,t}\,\beta_{k,t}}
     {\alpha_{k,t}\,\beta_{k,t-1}} \frac{z_{k,t+1}}{z_{k,t}}.\end{equation}
Substituting this into the sum, we obtain
\[\left((C_{k,t-1}-C_{k,t})\frac{\beta_{k,t}}
     {\beta_{k,t-1}}+\alpha_{k,t} A_{(k,t) \to (k,t+1)}\right)\frac{z_{k,t+1}}{\alpha_{k,t} z_{k,t}},\]
 and by Proposition \ref{prop:obscure}, the claim follows. In particular, we get that when $k=1$, the sum vanishes. 
 
 We now look at a row of vertical arrows, so fix $1 \leq s <i$. A similar argument, using Proposition \ref{prop:obscure} for the inductive step, shows that the scaled partial sums simplify as:
\[\sum_{t=1}^{k} A_{(s,t) \to (s+1,t)} \frac{z_{s+1,t}}{z_{s,t}}=(C_{s+1,k}-C_{s,k}) \frac{ z_{s+1,k}}{\beta_{s,k-1} z_{s,k}}.\]
In particular, when $k=j$, the sum vanishes, as $C_{s+1,j}=C_{s,j}=1$. 
\end{proof}

We are finally ready to prove Theorem \ref{thm:combo}.
\begin{proof}[Proof of Theorem \ref{thm:combo}]
Fix $1 \leq i \leq r$, and $1 \leq j \leq d-1$. We want to show that 
\[p_{H_{i,j}} \mathfrak{D}_{i,j}=p_{j} p_{i \times 1}-p_{H_{i,j+1}}-p_{H_{i+1,j}} \in J,\]
where we omit the last term if $i=r$.

We have shown in Corollary \ref{cor:arrowsum} that  $\mathfrak{D}_{i,j}$ is a sum over arrows in the ladder quiver with source or target in $i \times j$. By Corollary \ref{cor:vanishing}, many of the partial sums of arrows collapse to $0$: namely, those associated to internal columns of horizontal arrows and those associated to internal rows of vertical arrows. Thus:
\[ \mathfrak{D}_{i,j}=A_{(0,1) \to (1,1)} \frac{z_{1,1}}{z_{0,1}}+\sum_{s=1}^{i} A_{(s,j) \to (s,j+1)} \frac{z_{s,j+1}}{z_{s,j}}+\sum_{t=1}^{j} A_{(i,t) \to (i+1,t)} \frac{z_{i+1,t}}{z_{i,t}}.\]
The last term does not appear if $r=i$. 

We will compute each of the three terms in turn. Note that
\[A_{(0,1) \to (1,1)} \frac{z_{1,1}}{z_{0,1}}=C_{1,1} p_{1 \times 1}=\left(\prod_{t=1}^{j-1} \alpha_{1,t}\right) p_{1 \times 1}
=\left(\prod_{t=1}^{j-1} \frac{p_{1 \times(t+1)}\,p_{(1 \times(t-1))^i}}{p_{1 \times t}\,p_{(1 \times t)^i}}\right) p_{1 \times 1}=\frac{p_{i \times 1} p_{j}}{p_{H_{i,j}}},\]
as the product of $\alpha_{1,t}$ telescopes.

For the next summand, note that for any $1 \leq s \leq i$, using our boundary conventions and Theorem \ref{thm:othersum},
\[A_{(s,j) \to (s,j+1)}=C_{s-1,j-1}-1=-\frac{p_{(s \times (j-1))^i}}{p_{(s-1) \times (j-1)} p_{H_{i,j}}}.\]

We now show by induction that 
\[\sum_{s=k}^{i} A_{(s,j) \to (s,j+1)} \frac{z_{s,j+1}}{z_{s,j}}=-\frac{p_{(k \times j)^i}}{p_{H_{i,j}}p_{(k-1) \times j}}.\]
Observe that
\[A_{(i,j) \to (i,j+1)} \frac{z_{i,j+1}}{z_{i,j}}=-\frac{p_{(i \times (j-1))^i}}{p_{H_{i,j}} p_{(i-1) \times (j-1)}} \frac{ p_{i \times (j+1)} p_{(i-1) \times (j-1)}}{p_{(i-1) \times j} p_{i \times j}}=-\frac{ p_{i \times (j+1)} }{p_{H_{i,j}} p_{(i-1) \times j} }.\]
As  $p_{i \times (j+1)}=p_{(i \times j)^i}$, this shows the $k=i$ base case. 
By induction, 
\[\sum_{s=k-1}^{i} A_{(s,j) \to (s,j+1)} \frac{z_{s,j+1}}{z_{s,j}}=-\frac{p_{(k \times j)^i}}{p_{H_{i,j}} p_{(k-1) \times j}}-\frac{p_{((k-1) \times (j-1))^i}}{p_{(k-2) \times (j-1)} p_{H_{i,j}}} \frac{z_{k-1,j+1}}{z_{k-1,j}},\]
which simplifies to the desired formula:
\[-\frac{1}{p_{H_{i,j}} p_{(k-1) \times j} p_{(k-2) \times j}}(p_{(k \times j)^i} p_{(k-2) \times j}+p_{((k-1) \times (j-1))^i} p_{(k-1) \times (j+1)})=-\frac{p_{((k-1) \times j)^i}}{p_{H_{i,j}}p_{(k-2) \times j}}.\]
The last equality uses the Pl\"ucker relation $E^i_{k-1,j}.$ Thus
\[\sum_{s=1}^{i} A_{(s,j) \to (s,j+1)} \frac{z_{s,j+1}}{z_{s,j}}=-\frac{p_{(1 \times j)^i}}{p_{H_{i,j}}}=-\frac{p_{H_{i,j+1}}}{p_{H_{i,j}}}.\]

This completes the proof if $r=i$. Otherwise, for the last summand, note that for $1 \leq t \leq j$,
\[A_{(i,t) \to (i+1,t)}=C_{i+1,t}-C_{i,t-1}+C_{i-1,t-1}-C_{i,t}=C_{i-1,t-1}-1=-\frac{p_{(j,t^{i-1})}}
     {p_{(i-1) \times (t-1)}\,p_{H_{i,j}}}.\]
We show by induction that 
\[\sum_{t=k}^{j} A_{(i,t) \to (i+1,t)} \frac{z_{i+1,t}}{z_{i,t}}=-\frac{p_{(j,k^i)}}{p_{H_{i,j}}p_{i \times (k-1)}}.\]
Note that 
\[A_{(i,j) \to (i+1,j)} \frac{z_{i+1,j}}{z_{i,j}}=
-\frac{p_{(i+1) \times j}}{p_{H_{i,j}} p_{i \times (j-1)}},\]
as desired. We can then use induction to compute that
\[\sum_{t=k}^{j} A_{(i,t) \to (i+1,t)} \frac{z_{i+1,t}}{z_{i,t}}=-\frac{p_{(j,(k+1)^i)}}{p_{H_{i,j}}p_{i \times k}}+A_{(i,k) \to (i+1,k)} \frac{z_{i+1,k}}{z_{i,k}}.\]
This simplifies to
\[\frac{-1}{p_{H_{i,j}}p_{i \times k}p_{i \times (k-1)}}({p_{(j,(k+1)^i)}}p_{i \times (k-1)}+{p_{(j,k^{i-1})}} {p_{(i+1) \times k}})=\frac{-p_{i \times k} p_{(j,k^i)}}{p_{H_{i,j}}p_{i \times k}p_{i \times (k-1)}}=\frac{-p_{(j,k^i)}}{p_{H_{i,j}}p_{i \times (k-1)}},\]
where the first equality comes from the transposed $E^{j}_{k,i}$ relation. Finally, we obtain that
\[\sum_{t=1}^{j} A_{(i,t) \to (i+1,t)} \frac{z_{i+1,t}}{z_{i,t}}=-\frac{p_{(j,1^i)}}{p_{H_{i,j}}}=-\frac{p_{H_{i+1,j}}}{p_{H_{i,j}}}.\]
\end{proof}

\begin{proof}[Proof of Corollary \ref{cor:combo}] To prove this result, we adjust the proof above to account for the fact that some of the arrows involved in the computation of $\mathfrak{D}_{i,d}$ involve boundary $z_{i,d+1}$. The same proof gives that 
\[p_{H_{i,d}} \mathfrak{D}_{i,d}\equiv {p_{i \times 1} p_{d}}-{P_{H_{i,d+1}}(p_{1 \times 1}, \dots, p_{r \times 1})}+Z-{p_{H_{i+1,d}}} \pmod{J},\]
where 
\[Z:={p_{H_{i,d}}} \sum_{s=1}^{i} A_{(s,d) \to (s,d+1)} \left(\frac{z_{s,d+1} p_{(s-1) \times (d-1)}}{p_{s \times d}}-\frac{P_{s \times (d+1)}(p_{1 \times 1}, \dots, p_{r \times 1}) p_{(s-1) \times (d-1)}}{p_{(s-1) \times d}p_{s \times d}}\right).\]
Note that $p_{H_{i,d}} \mathfrak{D}_{i,d} -Z \in J$, as up to elements in $J$, Pl\"ucker coordinates satisfy Schur polynomial relations. 

Substituting in 
\[  A_{(s,d) \to (s,d+1)} =-\frac{p_{(s \times (d-1))^i}}{p_{(s-1) \times (d-1)} p_{H_{i,d}}},\]
we get that 
\[Z=-\sum_{s=1}^{i} \frac{p_{(s \times (d-1))^i}}{p_{s \times d}} \left({z_{s,d+1}}-\frac{P_{s \times (d+1)}(p_{1 \times 1}, \dots, p_{r \times 1}) }{p_{(s-1) \times d}}\right).\]
As all the denominators are frozen, $p_{H_{i,d}} \mathfrak{D}_{i,d} \in J$. So $Z \in J$. 

Note that
\[-Z={z_{i,d+1}}-\frac{P_{i \times (d+1)}(p_{1 \times 1}, \dots, p_{r \times 1}) }{p_{(i-1) \times d}}+\sum_{s=1}^{i-1} \frac{p_{(s \times (d-1))^i}}{p_{s \times d}} \left({z_{s,d+1}}-\frac{P_{s \times (d+1)}(p_{1 \times 1}, \dots, p_{r \times 1}) }{p_{(s-1) \times d}}\right).\]
Since all the denominators are frozen, an easy inductive argument gives that 
\[{z_{i,d+1}}-\frac{P_{i \times (d+1)}(p_{1 \times 1}, \dots, p_{r \times 1}) }{p_{(i-1) \times d}} \in J.\]

\end{proof}
\bibliographystyle{amsplain}
\bibliography{bibliography}
\end{document}